\documentclass[11pt, reqno]{amsart}

\usepackage{amscd}
\usepackage{amsfonts}
\usepackage{amsmath}
\usepackage{amssymb}
\usepackage{amstext}
\usepackage{amsthm}
\usepackage{xcolor}
\usepackage{enumerate}
\usepackage{verbatim}
\usepackage{enumitem, cases}
\usepackage{hyperref}
  
\DeclareMathOperator{\Tr}{Tr}
\DeclareMathOperator{\End}{End}
\DeclareMathOperator{\ad}{ad}
\DeclareMathOperator{\Id}{Id}
\DeclareMathOperator{\re}{Re}
\DeclareMathOperator{\im}{Im}
\DeclareMathOperator{\Aut}{Aut}
\DeclareMathOperator{\Isot}{Isot}
\DeclareMathOperator{\Hom}{Hom}
\DeclareMathOperator{\rank}{rank}

\theoremstyle{plain}
\newtheorem{theorem}{Theorem}[section]
\newtheorem{lemma}[theorem]{Lemma}
\newtheorem{proposition}[theorem]{Proposition}
\newtheorem{corollary}[theorem]{Corollary}

\newtheorem{remark}[theorem]{Remark}

\numberwithin{equation}{section}
\title[]{K\"ahler potentials with constant gradient norm 
and affine homogeneous realizations of bounded symmetric domains}
\date{\today}
\date\today
\author{Kang-hyurk Lee and Aeryeong Seo}
\address{Department of Mathematics and Research Institute of Natural Science, Gyeongsang
National University, Jinju, Gyeongnam, 52828, The Republic of Korea}
\email{nyawoo@gnu.ac.kr}
\address{Department of Mathematics, Kyungpook National University,
80, Daehak-ro, Buk-gu, Daegu, 41566, Republic of Korea}%
\email{aeryeong.seo@knu.ac.kr}


\begin{document}

\maketitle

\begin{abstract}
We show that a K\"ahler potential of the Bergman metric on a bounded symmetric domain has constant gradient norm if and only if it is of the form $\log\big(K(z,\bar z)/|K(z,\bar\xi)|^2\big)+C$ for some Shilov boundary point $\xi$ and constant $C$. We also study affine homogeneous realizations of bounded symmetric domains. We prove that every biholomorphism from an affine homogeneous domain onto a bounded symmetric domain is the composition of an affine map, a quadratic polynomial automorphism, and the inverse of a Cayley transform. When the domain is irreducible of rank at least two, the quadratic part is trivial, so every affine homogeneous realization is affinely equivalent to the Siegel realization. In contrast, the unit ball admits a continuous family of affinely inequivalent affine homogeneous realizations.
\end{abstract}
%\tableofcontents

\section{Introduction}
Following Gromov~\cite{G91}, a compact complex manifold $X$ is called \emph{K\"ahler hyperbolic} if it admits a K\"ahler metric whose K\"ahler form $\omega$ is $\tilde d$-bounded on the universal cover $\pi\colon\widetilde X\to X$, that is, $\widetilde\omega:=\pi^*\omega=d\alpha$ for some $1$-form $\alpha$ on $\widetilde X$ with $\|\alpha\|_{L^\infty(\widetilde\omega)}<\infty$.
Gromov introduced this notion in connection with the Hopf--Chern conjecture. He showed that every K\"ahler hyperbolic manifold $X$ of complex dimension $n$ satisfies $(-1)^n\chi(X)>0$, and that its canonical bundle is big, so that $X$ is projective.
Typical examples are compact K\"ahler manifolds homotopy equivalent to compact Riemannian manifolds of negative sectional curvature, and compact quotients of bounded symmetric domains.

We call a function $\varphi\colon\widetilde X\to\mathbb R$ a \emph{(K\"ahler) potential} of $\widetilde\omega$ if $\sqrt{-1}\partial\bar\partial\varphi=\widetilde\omega$.
If $\widetilde X$ is Stein and $[\widetilde\omega]=0$ in $H^2(\widetilde X,\mathbb R)$, for instance, if $\widetilde X$ is a contractible Stein manifold, then $\widetilde\omega$ admits a global potential $\varphi$.
Moreover, if $\|\partial\varphi\|_{\widetilde\omega}$ is bounded, then $\alpha=\frac{\sqrt{-1}}{2}(\bar\partial\varphi-\partial\varphi)$ is a bounded primitive of $\widetilde\omega$.
In this paper we focus on potentials whose gradient norm $\|\partial\varphi\|_{\widetilde\omega}$ is constant. We refer the reader to \cite{CLY20,CL21,L21,CLS23,LS24,CLS26} for previous results on K\"ahler potentials with constant gradient norm.

Such potentials arise naturally on bounded homogeneous domains~\cite{KO07}.
Let $\Omega\subset\mathbb C^n$ be a bounded domain with Bergman K\"ahler form $\omega$, and let $H\colon D\to\Omega$ be a biholomorphism from an affine homogeneous domain $D$. By Vinberg--Gindikin--Piatetski-Shapiro \cite{VGP63}, such a $D$ exists whenever $\Omega$ is homogeneous.
Since affine automorphisms of $D$ have constant Jacobian determinant, each $\gamma\in\mathrm{Aff}(D)$ changes $\log K_D(w,\bar w)$ only by an additive constant, and hence $\partial\log K_D$ is $\mathrm{Aff}(D)$-invariant.
As $\mathrm{Aff}(D)$ acts transitively by isometries of the Bergman metric, $\log K_D\circ H^{-1}$ is a K\"ahler potential of $\omega$ with constant gradient norm.

When $\Omega$ is a bounded symmetric domain in its Harish-Chandra realization and $D=\mathcal S_\xi$ is its Siegel realization with respect to a Shilov boundary point $\xi$~\cite{KW65B}, this potential is, up to an additive constant,
$$
  \varphi_\xi(z):=\log\frac{K(z,\bar z)}{|K(z,\bar\xi)|^2}.
$$
This raises the following two questions for a bounded symmetric domain $\Omega$:
\begin{enumerate}
  \item[(Q1)] Are the $\varphi_\xi$, $\xi\in\mathrm{Shil}(\Omega)$, the only K\"ahler potentials of $\omega$ with constant gradient norm?
  \item[(Q2)] Which affine homogeneous domains are biholomorphic to $\Omega$, and what do the biholomorphisms look like?
\end{enumerate}
For the unit disc, (Q1) was answered in~\cite{CLY20}, and for the unit ball in~\cite{LS24}, the value of the constant for every bounded symmetric domain was determined in~\cite{CLS26}.

Throughout the paper, a bounded symmetric domain $\Omega\subset \mathbb C^n$ is always given in its (circular) Harish-Chandra realization. 
In this realization the Bergman kernel $K(z,\overline w)$ extends to $\Omega\times\overline\Omega$, and the Shilov boundary of $\Omega$ is the set of maximal tripotents of $V$, see Section \ref{preliminaries} for more details.

\medskip

Our first main theorem is the answer to (Q1).
\begin{theorem}\label{main1}
Let $\Omega$ be a bounded symmetric domain and $\omega$ be the K\"ahler form of its Bergman metric.
Suppose that there exists a function $\varphi\colon \Omega\to \mathbb R$ such that $\sqrt{-1}\partial\overline\partial \varphi = \omega$ and $\|\partial\varphi\|_{\omega}$ is constant on $\Omega$. Then $\varphi$ is of the form 
$$
\varphi_\xi(z) =\log\frac{K(z,\overline z)}{|K(z,\overline\xi)|^2} 
$$
for some Shilov boundary point $\xi$, up to additive real constant.

If $\Omega=\Omega_1\times\cdots\times \Omega_s$ with irreducible factors $\Omega_j$, then $$
\|\partial\varphi\|_{\omega}
=\bigg(\sum_{j=1}^s r_j c_j\bigg)^{1\over 2},
$$
where $r_j$ and $c_j$ are  the rank and the genus of $\Omega_j$, respectively. 
\end{theorem}
\begin{remark}
The uniqueness of the constant was proved in \cite{CLS26}.
Such potential functions were also studied in \cite{SYY26} and \cite{CY23}.
\end{remark}

Vinberg--Gindikin--Piatetski-Shapiro~\cite{VGP63} showed that every bounded homogeneous domain is biholomorphic to an affine homogeneous Siegel domain of the second kind, and for bounded symmetric domains such realizations are given explicitly by the Cayley transforms of Kor\'anyi--Wolf~\cite{KW65B}. By a theorem of Kaup--Matsushima--Ochiai~\cite{KMO70}, two Siegel domains of the second kind are biholomorphic if and only if they are affinely equivalent. Hence the Siegel domain realization of a bounded homogeneous domain is unique up to affine equivalence. However, an affine homogeneous domain need not be a Siegel domain (see Theorem~\ref{thm:ball}), and (Q2) asks for a description of all affine homogeneous realizations without this restriction.

\medskip

To answer (Q2), we first fix some notation.
Let $\Omega\subset V\cong \mathbb C^n$ be a bounded symmetric domain in its
circular realization, and let $\xi$ be a point of the Shilov boundary of $\Omega$.
Then $\xi$ is a maximal tripotent, and $V$ admits the Peirce decomposition
$V=V_2(\xi)\oplus V_1(\xi)$ (see Section~\ref{preliminaries} or \cite{L77}).
Let $A(\xi)$ be the real form of $V_2(\xi)$ fixed by the involution
$z\mapsto Q(\xi)\overline z$, and let $\im$ denote the imaginary part
with respect to $V_2(\xi)=A(\xi)\oplus iA(\xi)$.
There exist a symmetric cone $\Lambda_\xi\subset A(\xi)$ and a
$\Lambda_\xi$-positive Hermitian map
$H_\xi\colon V_1(\xi)\times V_1(\xi)\to V_2(\xi)$ such that the Cayley transform
$C_\xi$ associated with $\xi$ maps $\Omega$ biholomorphically onto
the Siegel domain
$$
\mathcal S_\xi = \left\{ z_2+z_1\in V_2(\xi)\oplus V_1(\xi) :
\im(z_2)-H_\xi(z_1,z_1)\in\Lambda_\xi \right\}.
$$

Our answer involves two further objects on $V_2(\xi)\oplus V_1(\xi)$,
namely a family of quadratic changes of coordinates and
a rotational vector field on $\mathcal S_\xi$.
First, we consider polynomial automorphisms that modify $\mathcal S_\xi$ by
a quadratic term in $z_1$. For a complex symmetric bilinear map
$\Theta\colon V_1(\xi)\times V_1(\xi)\to V_2(\xi)$, define
$$
\Phi_\Theta(z_2,z_1)=\Bigl(z_2+\tfrac12\Theta(z_1,z_1),\,z_1\Bigr).
$$
The inverse of $\Phi_\Theta$ is $\Phi_{-\Theta}$, and $\Phi_0$ is the identity.
Second, since $H_\xi$ is Hermitian, the rotations
$$
(z_2,z_1)\mapsto(z_2,e^{\sqrt{-1}t}z_1),\qquad t\in\mathbb R,
$$
preserve $\mathcal S_\xi$. We denote by $U_\xi$ the holomorphic vector field
generating this one-parameter group. In the coordinates $(z_2,z_1)$ it is given by
$$
U_\xi=\sqrt{-1}\sum_k z_1^k\,\frac{\partial}{\partial z_1^k}.
$$

\medskip

Our answer to (Q2) is the following.
\begin{theorem}\label{main2}
Let $D\subset V\cong\mathbb C^n$ be an affine homogeneous domain and let
$H\colon D\to\Omega$ be a biholomorphism onto a bounded symmetric domain
$\Omega$.
\begin{enumerate}
\item \label{normal form} There exist a Shilov boundary point $\xi$ of
  $\Omega$, a complex affine map $A$ of $\mathbb C^n$ and a complex symmetric
  bilinear map $\Theta\colon V_1(\xi)\times V_1(\xi)\to V_2(\xi)$ such that
  $$
    H=C_\xi^{-1}\circ\Phi_\Theta\circ A .
  $$
\item \label{iff U} In \eqref{normal form}, $\Theta=0$ if and only if the vector
  field $(C_\xi\circ H)^*U_\xi$ on $D$ is affine. In this case
  $H=C_\xi^{-1}\circ A$, and $D$ is affinely equivalent to $\mathcal S_\xi$.
\item \label{higher rank} If $\Omega$ is irreducible and
  $\rank\Omega\ge2$, then $\Theta=0$ in \textup{(1)}. Consequently,
  every affine homogeneous domain biholomorphic to $\Omega$ is affinely
  equivalent to $\mathcal S_\xi$.
\end{enumerate}
\end{theorem}
A bounded symmetric domain $\Omega$ is said to be of \emph{tube type} if
$V_1(\xi)=\{0\}$ for some, and hence every, Shilov boundary point $\xi$ of $\Omega$.
In this case, $\mathcal S_\xi$ is the tube domain
over the symmetric cone $\Lambda_\xi$. Moreover, $\Phi_\Theta$ is the identity
and $U_\xi=0$. Hence Theorem~\ref{main2} yields the following corollary.

\begin{corollary}\label{tube type}
Let $\Omega$ be a bounded symmetric domain of tube type, and let $\xi$ be a
Shilov boundary point of $\Omega$. Then every affine homogeneous domain
in $\mathbb C^n$ that is biholomorphic to $\Omega$ is affinely equivalent
to the tube domain $\mathcal S_\xi$.
\end{corollary}
Corollary~\ref{tube type} applies to the irreducible domains $\Omega^{I}_{p,p}$, $\Omega^{II}_{2p}$, $\Omega^{III}_{p}$, $\Omega^{IV}_{n}$ and $\Omega^{VI}_{27}$, and to their products (see Section~\ref{irreducible BSDs}). 
In particular, it applies to polydiscs.

\medskip 

In a different direction, Mok and Tsai~\cite{MT92} studied convex realizations of an irreducible bounded symmetric domain $\Omega$ of rank $r\ge 2$. They proved that every bounded convex domain biholomorphic to $\Omega$ is affinely equivalent to its Harish-Chandra realization, and that every unbounded convex realization of $\Omega$ is, up to an affine transformation and an automorphism of $\Omega$, the image of a partial Cayley transform~\cite{WK65}. In particular, $\Omega$ has exactly $r$ affinely inequivalent unbounded convex realizations. 
The Siegel realization $\mathcal S_\xi$ is obtained from the full Cayley transform, and the other $r-1$ Siegel domains are of the third kind. Theorem~\ref{main2}~\eqref{higher rank} can be viewed as an analogue of this rigidity in which convexity is replaced by affine homogeneity.

Let $n\ge2$. After a linear change of coordinates, the Siegel realization of $\mathbb B^n$ is
$$
\mathcal S=\{(w,z)\in\mathbb C\times\mathbb C^{n-1}:\ \mathrm{Im}\,w>|z|^2\},
$$
with $V_2(\xi)=\mathbb C$ and $V_1(\xi)=\mathbb C^{n-1}$. 
Define $D_\sigma=\Phi_{\Theta_\sigma}^{-1}(\mathcal S)$ with $$
\Theta_\sigma(z,z)=-2\sqrt{-1}\sum_j\sigma_jz_j^2.
$$

The condition on $U_\xi$ in Theorem~\ref{main2}~\eqref{iff U} and the rank assumption in Theorem~\ref{main2}~\eqref{higher rank} cannot be removed. For the unit ball $\mathbb B^n$ with $n\ge 2$, we have $V_1(\xi)=\mathbb C^{n-1}\neq\{0\}$, and nonzero bilinear maps $\Theta$ actually occur. Indeed, for $\Theta=\Theta_\sigma$ a direct computation gives
$$
  \Phi_{\Theta_\sigma}^*U_\xi
  = -2\sum_{j=1}^{n-1}\sigma_j z_j^2\,\frac{\partial}{\partial w}
    + \sqrt{-1}\sum_{k=1}^{n-1} z_k\,\frac{\partial}{\partial z_k},
$$
which is not affine unless $\sigma=0$. The following theorem shows that the domains $D_\sigma$ are affine homogeneous and that, up to affine equivalence, they are the only affine homogeneous realizations of $\mathbb B^n$. 

\begin{theorem}\label{thm:ball}
For $\sigma=(\sigma_1,\dots,\sigma_{n-1})$ with $\sigma_1\ge\cdots\ge\sigma_{n-1}\ge0$, let
$$
D_\sigma:=\Bigl\{( \zeta,\eta)\in\mathbb  C\times\mathbb C^{n-1}: \im \zeta>|\eta|^2+\re\sum_{j=1}^{n-1}\sigma_j\eta_j^2\Bigr\}.
$$
\begin{enumerate}
\item Each $D_\sigma$ is an affine homogeneous domain biholomorphic to $\mathbb B^n$. \label{affine homogeneous}
\item Every affine homogeneous domain $D\subset\mathbb C^n$ biholomorphic to $\mathbb B^n$ is affinely equivalent to  $D_\sigma$ for some $\sigma$. \label{biholo to Bn}
\item $D_\sigma$ is convex if and only if $\sigma_1\le1$. \label{convex}
\item $D_\sigma$ is affinely equivalent to $D_\mu$ if and only if $\sigma = \mu$. In particular, $D_\sigma$ is affinely equivalent to a Siegel domain if and only if $\sigma=0$. \label{affinely equivalent}
\end{enumerate}
\end{theorem}

The paper is organized as follows. In Section~\ref{preliminaries}, we recall the Jordan triple system associated with a bounded symmetric domain, the Peirce decomposition with respect to a tripotent, the Cayley transform onto the Siegel realization, and the graded Lie algebra of infinitesimal automorphisms of a Siegel domain of the second kind due to Kaup--Matsushima--Ochiai~\cite{KMO70}. Section~\ref{Main1} is devoted to the proof of Theorem~\ref{main1}. In Section~\ref{Main2}, we study affine homogeneous realizations of bounded symmetric domains and prove Theorem~\ref{main2} and Corollary~\ref{tube type}. Finally, in Section~\ref{Ball}, we classify the affine homogeneous realizations of the unit ball and prove Theorem~\ref{thm:ball}.

Throughout the paper, we follow the notation of Loos~\cite{L77}.

\bigskip

{\bf Acknowledgement} This work was supported by Samsung Science and Technology Foundation under Project Number SSTF-BA2201-01. The  second  named author was supported by the National Research Foundation of Korea (NRF) grant funded by the Korea government (MSIT) (No. RS-2025-00561084).

\section{Preliminaries}\label{preliminaries}
In this section, we {recall the Jordan pair associated with a bounded symmetric domain and the Peirce decompositions with respect to a tripotent and a frame}. For more details, see \cite{L77}.

\subsection{Irreducible bounded symmetric domains}\label{irreducible BSDs}
In their Harish-Chandra realizations, the irreducible bounded symmetric
domains of classical type are the following.
\begin{enumerate}
\item \textbf{Type I.} For $1\le p\le q$,
$$
\Omega^{I}_{p,q}=\{Z\in M^{\mathbb C}_{p,q} \mid I_p-ZZ^*>0\}.
$$
\item \textbf{Type II.} For $n\ge5$,
$$
\Omega^{II}_{n}=\{Z\in M^{\mathbb C}_{n,n} \mid I_n-ZZ^*>0,\ Z^t=-Z\}.
$$
\item \textbf{Type III.} For $n\ge2$,
$$
\Omega^{III}_{n}=\{Z\in M^{\mathbb C}_{n,n} \mid I_n-ZZ^*>0,\ Z^t=Z\}.
$$
\item \textbf{Type IV.} For $n\ge5$,
$$
\Omega^{IV}_{n}=\{z\in\mathbb C^{n} \mid \|z\|^2<1,\ 1-2\|z\|^2+|z^tz|^2>0\}.
$$
\end{enumerate}
Here, $M^{\mathbb C}_{p,q}$ denotes the space of complex $p\times q$ matrices.
The ranges of $p,q,n$ exclude the low-dimensional coincidences
$\Omega^{II}_3\cong\mathbb B^3$, $\Omega^{II}_4\cong\Omega^{IV}_6$,
$\Omega^{IV}_3\cong\Omega^{III}_2$ and $\Omega^{IV}_4\cong\Omega^{I}_{2,2}$.
There are two irreducible bounded symmetric domains of exceptional type,
$$\Omega^{V}_{16}\quad\text{ and }\quad \Omega^{VI}_{27},
$$
of complex dimensions $16$ and $27$,
associated with $E_6$ and $E_7$, respectively.

\subsection{Jordan {pairs} and bounded symmetric domains}
Let $\Omega$ be a circled bounded symmetric domain in a finite dimensional {complex} vector space $V$.
Let $G$ be the identity component of $\Aut(\Omega)$ and $\frak g$ be its Lie algebra.
For every $v\in V$, let $\xi_v$ be the unique vector field in $\frak g$ which takes the value $v$ at the origin.
Then $v-\xi_v(z)$ is a homogeneous quadratic polynomial in $z$ and is complex antilinear in $v$ (\cite[Lemma~2.3]{L77}).
Write
$$
v-\xi_v(z) = Q(z) \overline v.
$$
Then, for each $z\in V$, the map $Q(z)\colon \overline V\to V$ is complex linear, and
$Q\colon V\to \Hom(\overline V, V)$ is a homogeneous quadratic polynomial map.
Its polarization $Q(x,z)\colon \overline V\to V$, defined by
\begin{equation}\label{Q}
    Q(x,z) := Q(x+z)-Q(x)-Q(z), \qquad x,z\in V,
\end{equation}
is complex bilinear and symmetric in $(x,z)$, and it satisfies $Q(x,x)=2Q(x)$.
For $x,y,z\in V$, we define the triple product $\{x\overline y z\}\in V$
and the linear operator $D(x,\overline y)\colon V\to V$ by
\begin{equation}\label{triple}
    \{x\overline y z\} := D(x,\overline y)z := Q(x,z)\overline y.
\end{equation}
The triple product is complex linear and symmetric in $x$ and $z$,
and it is conjugate linear in $y$.
Define $\overline Q\colon \overline V\to \Hom(V,\overline V)$ by
$$
\overline Q (\overline z) v
:= \overline{Q(z)} v
= \overline{Q(z)\overline v}.
$$
{The pair $(V,\overline V)$ together with the quadratic maps $(Q,\overline Q)$ is a \emph{Jordan pair} in the sense of~\cite[\S1]{L77}, and $\{x\overline yz\}$ is its triple product.}
Let $B\colon V\times\overline V\to \End(V)$ be the Bergman operator given by
$$
B(x,\overline y) = {\mathrm{Id}} - D(x,\overline y) + Q(x)\overline{Q(y)}
$$
for $x,y\in V$.
Then the Bergman kernel $K$ of $\Omega$ is
$$
K(x,\overline y) = \mu(\Omega)^{-1} \det B(x,\overline y)^{-1},
$$
where $\mu$ denotes the Lebesgue measure on $V\cong \mathbb C^n$ and
$\mu(\Omega)$ is the Euclidean volume of $\Omega$.
Moreover, the Bergman metric at $0$ is
$$
g_0(u,\overline v) = \Tr D(u,\overline v).
$$
{By~\cite[Lemma~2.6]{L77}, $g_0$ is positive definite and \emph{associative}, that is,}
\begin{equation}\label{adjoint}
g_0(D(u,\overline v) w,\overline z) = g_0\left(w,\overline{D(v,\overline u) z} \right){.}
\end{equation}
At an arbitrary point $z\in\Omega${, the Bergman metric is given by}
\begin{equation}\label{g_z}
g_z(u,\overline v) = g_0(B(z,\overline z)^{-1} u , \overline v){,}
\end{equation}
{and hence}
$$
g_z^{-1}(u,\overline  v) = g_0(B(z,\overline z) u,\overline v).
$$
\begin{lemma}\label{nondegenerate}
  For $a\in\Omega$ and $b\in\overline\Omega${, the closure of $\Omega$,} the sesquilinear form
  $$
    H_{a,b}(u,\overline v)
    := \partial_u\overline\partial_v \log K(z,\overline w)\big|_{(z,w)=(a,b)}
  $$
  is nondegenerate.
\end{lemma}

\begin{proof}
  We only need to show it for irreducible $\Omega$.
  Let $h(z,\overline w)$ denote the generic norm of $\Omega${. Then} the Bergman kernel is of the form
  $$
  K(z,\overline w)=ch(z,\overline w)^{-c_{\Omega}}{,}
  $$
  where $c_\Omega$ is the genus of $\Omega$ and ${c>0}$.
  Note that $h(z,\overline w)\neq 0$ for {all} $z\in\Omega$ and $w\in\overline\Omega${. Equivalently,}
  $B(z,\overline w)$ is invertible.

  Both sides of \eqref{g_z} are real-analytic on $\Omega$ and extend to
  functions holomorphic in $(z,\overline w)$, rational with poles only on
  $\{h(z,w)=0\}$. By uniqueness of polarization and the identity theorem
  on the connected set $\{h\neq 0\}$, we obtain
  $$
    H_{a,b}(u,\overline v) = g_0\big(B(a,\overline b)^{-1}u,\overline v\big)
  $$
  for all $u,v\in V$. If $H_{a,b}(u,\overline v)=0$ for all $v$, then
  positive-definiteness of $g_0$ gives $B(a,\overline b)^{-1}u=0$, hence $u=0$.
\end{proof}

\begin{comment}
\begin{lemma}\label{transform}
    For any tripotent $e$, $2g_0(z,\overline{e}) = g_0(Q(e,z)\overline{e}, \overline{e})$.
\end{lemma}
\begin{proof}
    By $g_0(\{ u\overline{v} w\}, \overline{y}) = g_0(w, \{\overline{v} u \overline{y}\})$ in \cite[Lemma~2.6 (4)]{L77}, setting $u=e$, $v=e$, $w=z$, and $y=e$ yields
    $$ g_0(\{e\overline{e}z\}, \overline{e}) = g_0(z, \{\overline{e}e\overline{e}\}). $$
    As $e$ is a tripotent, we have
    $\{\overline{e}e\overline{e}\} = 2\overline{Q(e)\overline{e}} = 2\overline{e}$. Substituting this into the right side gives $2g_0(z, \overline{e})$.
    Since  $Q(e,z)\overline{e} = \{e\overline{e}z\}$ by the definition, substituting this into the left side completes the proof.
\end{proof}
\end{comment}
\subsection{Peirce decomposition and tripotents}
Let $(V,\overline V)$ be a Jordan pair. An element $e\in V$ is called a \emph{{tripotent}} if
$$
D(e,\overline e) e = 2e{,}
$$
{or} equivalently{,}
$$
Q(e)\overline e = e.
$$
    {Let $e$ be a tripotent of $V$.}
    Then $V$ decomposes {as}
    $$
    V=V_2(e)\oplus V_1(e)\oplus V_0(e){,}
    $$
    where $ V_\alpha(e)$ is the $\alpha$-eigenspace of $D(e,\overline e)$.
    The $V_\alpha(e)$ are orthogonal with respect to {$g_0$} and satisfy the multiplication rules
    $$
    \{V_\alpha(e), \overline{V_\beta(e)}, V_\gamma(e)\}\subset V_{\alpha-\beta+\gamma}{(e)},
    \quad \{V_2(e), \overline{V_0(e)}, V\} = \{V_0(e), \overline{V_2(e)}, V\} =0,
    $$
    where $V_k(e)=\{0\}$ for $k\notin\{0,1,2\}$.

    {A vector space $A$ with a commutative bilinear multiplication $xy$ is called a \emph{Jordan algebra}} if it satisfies $x^2(xy) = x(x^2y)$ for every $x,y\in A$, where $x^2=xx$.

    The space $V_2(e)$ is a complex Jordan algebra with the identity element $e$ and the complex antilinear involution $z_2 \mapsto z_2^* := Q(e)\overline{z_2}$.
    The Jordan product is given by
    $$
    xy:=\tfrac12\{x\,\bar e\,y\} = \frac{1}{2}D(x,\overline e)y,\qquad x,y\in V_2(e).
    $$
    Let $X$ be the set of self-adjoint elements in $V_2(e)$ with respect to this involution,
    $$
    X = \{ x \in V_2(e) : x^* = x \}.
    $$
    Then $X$ is a real Euclidean Jordan algebra {and $V_2(e) = X \oplus \sqrt{-1}X$.}

    Two tripotents $e,f\in V$ are called \emph{orthogonal} if $D(e,\overline f)=0$.
    We can define a partial ordering on the set of tripotents in $V$ by writing $c \le e$ if $e = c + c'$, where $c'$ is a tripotent orthogonal to $c$.
    A tripotent $e$ is \emph{primitive} (or minimal) if it is non-zero and minimal with respect to this ordering. This holds precisely when its top Peirce space is one-dimensional, namely $V_2(e) = \mathbb{C}e$.
    An orthogonal set of non-zero tripotents is linearly independent, and every tripotent can be decomposed as a sum of mutually orthogonal primitive tripotents. The maximum number of mutually orthogonal {non-zero} tripotents in $V$ is the rank of $V$, which we denote by $r${. It coincides with the rank of $\Omega$.}
    A \emph{frame} is a maximal orthogonal system of primitive tripotents, typically written as $\{e_1, \dots, e_r\}$.
    The rank of an arbitrary tripotent $c$ is defined as the rank of $V_2(c)$. If $c = e_1 + \cdots + e_k$ is a decomposition of $c$ into a sum of orthogonal primitive tripotents, then the rank of $c$ is exactly $k$.
    {A tripotent $c$ is called \emph{maximal} if its rank equals $r$. Equivalently, $V_0(c)=\{0\}$. The maximal tripotents form the Shilov boundary of $\Omega$~\cite{L77}.}

    {From now on we fix a maximal tripotent $e$ and a frame $e_1,\ldots, e_r$ with $e=e_1+\cdots+e_r$.} Then
    $$
    V=\bigoplus_{0\leq i\leq j\leq r} V_{ij},
    $$
    where
    \begin{align*}
        V_{ii} &= V_2(e_i), {\quad} i=1,\ldots, r,\\
        V_{ij}&=V_{ji} = V_1(e_i)\cap V_1(e_j), {\quad} 1\leq i<j\leq r,\\
        V_{i0}&=V_{0i} = V_1(e_i)\cap \bigcap_{j\neq i} V_0(e_j), {\quad} i=1,\ldots, r,\\
        V_{00} &= V_0(e_1)\cap\cdots\cap V_0(e_r){\ =V_0(e)=\{0\}}.
    \end{align*}
    The spaces $V_{ij}$ are orthogonal with respect to {$g_0$}.
    If $I\subset \{1,\ldots, r\}$ and $e_I = \sum_{i\in I} e_i$, then the Peirce spaces of $e_I$ are given by
    $$
    V_2(e_I) = \sum_{i,j\in I} V_{ij},\quad V_1(e_I) = \sum_{i\in I, j\notin I} V_{ij}, \quad V_0(e_I) = \sum_{i,j\notin I} V_{ij}.
    $$
    {In particular,
    $$
    V_2(e)=\bigoplus_{1\le i\le j\le r}V_{ij},\qquad V_1(e)=\bigoplus_{i=1}^r V_{i0},
    $$
    and $V_{ij}=A_{ij}\oplus\sqrt{-1}A_{ij}$ with $A_{ij}:=X\cap V_{ij}$ for $1\le i\le j\le r$.}
    The spaces $V_{ij}=V_{ji}$ satisfy the multiplication rule
$$
\{V_{ij},\overline{V_{jk}},V_{k\ell}\}\subset V_{i\ell},
$$
and all other types of products are zero \cite[Theorem~3.14]{L77}.
In other words, $\{V_{ab},\overline{V_{cd}},V_{ef}\}=0$ unless the index pairs can be ordered so that they form a chain $(i,j),(j,k),(k,\ell)$, in which case the product lies in $V_{i\ell}$.
    
    Let $z=\sum_{j=1}^r \lambda_j e_j$ where $\lambda_j\in\mathbb C$, and set $\lambda_0 =0$.
Let $y_{ij}\in V_{ij}${, $0\le i\le j\le r$.}
Then
\begin{equation}\label{operators_eigenvalues}
    \begin{aligned}
&D(z,\overline z) y_{ij} = \left(|\lambda_i|^2 + |\lambda_j|^2\right) y_{ij},\\
&Q(z)\overline y_{ij}= \lambda_i\lambda_j y_{ij}^*,\\
&Q(z)\overline{Q(z)} y_{ij} = |\lambda_i \lambda_j|^2 y_{ij},\\
 &B(z,\overline z) y_{ij} = (1-|\lambda_i|^2)(1-|\lambda_j|^2) y_{ij},
    \end{aligned}
\end{equation}
where $y^*=Q(e)\overline y$.
In particular,
\begin{equation}\nonumber
    \begin{aligned}
        &Q(z)\bar{z} = \sum_{i=1}^r \lambda_i |\lambda_i|^2 e_i,\\
        &B(z,\bar{z}) e_i = (1 - |\lambda_i|^2)^2 e_i.
    \end{aligned}
\end{equation}

In $X$ with unit $e$, a Jordan frame is a family $c_1,\dots,c_r$ of primitive idempotents with
$$
c_i^2=c_i,\quad 
c_ic_j=0\ (i\ne j),\quad 
c_1+\cdots+c_r=e .
$$
    A Jordan frame of $X$ is exactly a frame of $V$ whose sum is $e$.
    Every $x\in X$ can be written as
$$
x=\sum_{i=1}^r\lambda_ic_i,\quad \lambda_i\in\mathbb R,
$$
for some Jordan frame depending on $x$.

\subsection{Quadratic representation of the Euclidean Jordan algebra}
In this section, we review the quadratic representation of a Jordan algebra and the (quasi-)inverses in a Jordan pair. For more details, we refer the reader to \cite[Section 7]{L77} and \cite[Section II,3]{FK94}.

Let $e$ be a maximal tripotent. 
The quadratic representation of the Jordan algebra $V_2(e)$ is defined by
$$
P(x)=2L(x)^2-L(x^2)=Q(x)Q(\overline e)\big|_{V_2(e)},\qquad x\in V_2(e),
$$
where $L(x)y=xy$.
Note that $P(e)=\Id$ on $V_2(e)$.
For $y\in X$ the operator $P(y)$ preserves $X$, and its restriction to $X$ is the quadratic representation of $X$.

An element $a\in X$ is called \emph{invertible} if there exists $b\in X$ such that $P(a)b=a$ and $P(a)b^2=1$. 
An element $a\in X$ is called \emph{invertible} if $P(a)$ is invertible, and in this case its inverse is defined by $a^{-1}:=P(a)^{-1}a$. Then $a^{-1}$ is invertible and $P(a^{-1})=P(a)^{-1}$.
For $x\in X$ write $x=\sum_j\lambda_je_j$ for a Jordan frame $e_1,\dots,e_r$ and real numbers $\lambda_j$.
Since $P(x)$ acts on $V_{ij}$ by $\lambda_i\lambda_j$, the element $x$ is invertible if and only if $\lambda_j\neq0$ for all $j$, and in this case
$$
x^{-1}=\sum_j\frac{1}{\lambda_j}\,e_j .
$$
Moreover, $x\in\Lambda$ if and only if $\lambda_j>0$ for all $j$.

We say that $x\in X$ is \emph{quasi-invertible} if $1-x$ is invertible. 
Write $(1-x)^{-1} = 1+z$, then $z$ is called \emph{quasi-inverse} of $x$, and 
$$
z = (Id -2L(x)+P(x))^{-1} (x-x^2).
$$

For $(x,y)\in (V,\overline V)$, we say $(x,y)$ is \emph{quasi-invertible} if $x$ is quasi-invertible in the Jordan algebra $V^{(y)}$. 
For $x,y\in V$ with $B(x,\overline y)$ invertible, the quasi-inverse of $x$ is given as
$$
x^{\overline y} := B(x,\overline y)^{-1}(x - Q(x)\overline y).
$$
The formula~JP30 in \cite[Appendix]{L77} states 
\begin{equation}\nonumber
B(x,\overline y) D(x^{\overline y}, \overline w) = D(x, \overline w) - Q(x)\overline{ Q( y,  w)}.
\end{equation}
In particular,
\begin{equation}\label{shift}
    B(z,\overline z)D(z^{\overline z}, \overline v)
    = D(z,\overline v) - Q(z)\overline{Q( z,v)}.
\end{equation}

\subsection{A representation of the Jordan algebra $V_2(e)$ on $V_1(e)$}
For $x\in V_2(e)$, put
$$
\rho(x):=D(x,\overline e)|_{V_1(e)}\in\operatorname{End}(V_1(e)).
$$
By \cite[Lemma~10.2]{L77}, the map $\rho$ is a homomorphism of Jordan algebras satisfying $\rho(e)=\Id$ and
$$
\rho(xy)=\tfrac12\bigl(\rho(x)\rho(y)+\rho(y)\rho(x)\bigr),\qquad x,y\in V_2(e),
$$
and $\rho(x^*)$ is the adjoint of $\rho(x)$ with respect to $g_0$.
Moreover, by the Peirce rules, $\rho(e_i)$ is the projection $\pi_i\colon V_1(e)\to V_{i0}$ along $\bigoplus_{j\ne i}V_{j0}$, and $\rho(A_{12})V_{20}\subset V_{10}$.
For $a\in A_{12}$ we have
\begin{equation}\label{A12}
    a^2=\tfrac12|a|^2(e_1+e_2),
\end{equation}
where $|\cdot|$ is the norm given by $|x|^2=\Tr(x^2)$
(see \cite[Proposition~IV.1.4]{FK94}).
 
Moreover, assume  that $\Omega$ is irreducible, of non-tube type, and of rank at least $2$. Then $A_{ij}\neq\{0\}$
  for $i\neq j$.
Such a domain is one of $I_{r,s}$ with $2\le r<s$, $II_{2k+1}$ with $k\ge2$, and $E_6$, and by \cite{K68} we have
  \begin{equation}\label{dimensions}
  \begin{array}{c|c|c|c}
    & I_{r,s}\ (2\le r<s) & II_{2k+1}\ (k\ge2) & E_{16}\\ \hline
    \dim_{\mathbb R}A_{12} & 2 & 4 & 6\\\hline
    \dim_{\mathbb C}V_{i0} & s-r & 2 & 4
  \end{array}
  \end{equation}

\subsection{Cayley transforms and Siegel realizations}\label{Cayley_Siegel}

Let $\Omega$ be an irreducible bounded symmetric domain in $V$ and let $e$ be a maximal tripotent of $V$. 
Since $e$ is maximal, its Peirce-0 space is trivial, and the space decomposes entirely as 
$$
V = V_2(e) \oplus V_1(e).
$$
Let ${\Lambda} \subset X$ be the symmetric cone of strictly positive elements in $X$, The cone $\Lambda$ coincides with the interior of the set of squares $\{ x^2 : x \in X \}$. 

Define a mapping $H \colon V_1(e) \times V_1(e) \to V_2(e)$ using the Jordan triple product by 
$$
H(u, v) = \frac{1}{2} \{u \overline{v} e\} = \frac{1}{2} D(u, \overline{v})e.
$$
By the structural identities of the Jordan pair, $H$ is a ${\Lambda}$-Hermitian form. {More precisely}, $H(u,v)$ is complex linear in $u$, complex antilinear in $v$, satisfies $H(v, u) = H(u, v)^*$, and is {positive definite, that is,} $H(u, u) \in \overline{{\Lambda}} \setminus \{0\}$ for all $u \neq 0$.
Moreover, for any frame $e_1,\ldots, e_r$ with $e_1 +\cdots + e_r=e$ { and all $i,j$}, we have \begin{equation}
    H(V_{i0}, V_{j0})\subset V_{ij}.
\end{equation}

For any $z \in V$, we decompose it as $z = z_2 + z_1$ with respect to $V = V_2(e) \oplus V_1(e)$. We define the imaginary part of the Peirce-2 component by 
$$
\im (z_2) = \frac{1}{2\sqrt{-1}}(z_2 - z_2^*).
$$
The homogeneous Siegel domain of the second kind associated to the maximal tripotent $e$ is defined as 
$$
\mathcal{S}_e = \left\{ z_2 + z_1 \in V_2(e) \oplus V_1(e) : \im (z_2) - H(z_1, z_1) \in {\Lambda} \right\}.
$$
{The Cayley transform $C_e\colon\Omega\to\mathcal S_e$ associated with $e$ is a biholomorphism~\cite{KW65B}. Since the maximal tripotents are exactly the Shilov boundary points of $\Omega$, we write $C_\xi$ and $\mathcal S_\xi$ when $e=\xi$ is regarded as a Shilov boundary point.}

\subsection{Lie algebra structure of the Siegel domains of the second kind}
Let $\frak g_s$ be the real Lie algebra of infinitesimal automorphisms of the Siegel domain $\mathcal{S}_e$, whose elements are represented as complete holomorphic vector fields on $V = V_2(e) \oplus V_1(e)$. 
Following the descriptions of Kaup--Matsushima--Ochiai~\cite{KMO70},
we have
$$
\frak g_s = \frak g_{-1} \oplus \frak g_{-\frac{1}{2}} \oplus \frak g_0 \oplus \frak g_{\frac{1}{2}} \oplus \frak g_1,
$$
where $\frak g_{k} = \{ X\in \frak g_s : [E, X] = kX\}$ for the Euler vector field $E(z) = (z_2, \frac{1}{2} z_1)$. The subalgebra of affine automorphisms of $\mathcal{S}_e$ corresponds to
$$
\frak{aff}(\mathcal{S}_e) = \frak g_{-1} \oplus \frak g_{-\frac{1}{2}} \oplus \frak g_0.
$$
At a point $z = z_2 + z_1 \in V_2(e) \oplus V_1(e)$, a vector field in $\frak g_{-1}$ is of the form
    $$ 
    \left( a, 0 \right) \quad \text{for } a \in X,
    $$
    a vector field in $\frak g_{-1/2}$ is of  the form
    $$ 
    \left( 2\sqrt{-1}H(z_1, c), c \right) \quad \text{for } c \in V_1(e).
    $$
   Furthermore, elements of $\frak g_0$ act as linear vector fields 
   $$
   (L_2 z_2, L_1 z_1),
   $$ 
   where $L_2 \in \frak{gl}(V_2)$ belongs to the structure algebra {preserving $X$ and $\Lambda$}, and $L_1 \in \frak{gl}(V_1)$ satisfies the compatibility condition
    $$ L_2 H(u,v) = H(L_1 u, v) + H(u, L_1 v) $$
    for all $u, v \in V_1(e)$.
\begin{lemma}\label{g-}
    Let $\frak h\subset \frak g_s$ be a Lie subalgebra whose corresponding Lie subgroup acts affinely and transitively on $\mathcal S_e$.
    Then $\frak h$ contains $\frak g_-:=\frak g_{-1}\oplus \frak g_{- \frac{1}{2}}$.
\end{lemma}
\begin{proof}
Let $\frak k$ be the Lie subalgebra of $\frak g_s$ corresponding to the isotropy subgroup at a reference point $p=(\sqrt{-1}a, 0)$.
Note that $\frak{aff}(\mathcal S_e)\cap \frak k\subset \frak g_0$ and since $\frak k$ is compact, $\ad_X$ has purely imaginary eigenvalues for any $X\in\frak k$.
    Since $\frak h$ is affinely transitive on $\mathcal S_e$,  we have 
    $$
    \frak{aff}(\mathcal S_e) = \frak h + \frak k\cap \frak{aff}(\mathcal S_e).
    $$
    Write $E = E_{\frak h} + E_0 \in  \frak h + \frak k\cap \frak{aff}(\mathcal S_e)$.
    Since $\frak k\cap \frak{aff}(\mathcal S_e)\subset \frak g_0$, the adjoint operators $\ad_E$ and $\ad_{E_0}$ commute.
    This implies that they can be simultaneously diagonalized, and hence $\ad_{E_h} = \ad_E-\ad_{E_0}$
    has eigenvalue $k + \sqrt{-1}\theta$ for some $\theta\in \mathbb R$ with eigenspace $\frak g_{k}$.
    Hence $$
    \frak h = \frak h\cap \frak g_{-1} \oplus \frak h\cap \frak g_{-\frac{1}{2}} \oplus \frak h\cap \frak g_0.
    $$
    By $$
    \frak{aff}(\mathcal S_e) = \frak h\cap \frak g_{-1} \oplus \frak h\cap \frak g_{-\frac{1}{2}} \oplus \left( \frak h\cap \frak g_0+ \frak k\cap \frak{aff}(\mathcal S_e)\right)
    =\frak g_{-1} \oplus \frak g_{-\frac{1}{2}} \oplus \frak g_0
    $$
    we obtain $\frak h\cap\frak g_{-1} = \frak g_{-1}$ and $\frak h\cap \frak g_{-\frac{1}{2}} = \frak g_{-\frac{1}{2}}$.
\end{proof}

\section{Proof of Theorem~\ref{main1}}\label{Main1}
\subsection{Gradients of the prescribed potential}

\begin{lemma}[cf. Section~4.2 in \cite{SYY26} for unit balls and polydiscs]\label{potential with constant gradient}
Let $\Omega$ be a bounded symmetric domain and  $\varphi_\xi\colon\Omega\to\mathbb R$ be a function of the form
$$
\varphi_\xi(z) =\log\frac{K(z,\overline z)}{|K(z,\overline\xi)|^2}
$$
for some point $\xi\in \overline\Omega$.
Then  $\varphi_\xi$ satisfies $\sqrt{-1}\partial\overline\partial \varphi_\xi = \omega$ and for any $\gamma\in\Aut(\Omega)$,
$$\varphi_\xi\circ \gamma = \varphi_{\gamma^{-1}(\xi)} + C$$ 
for some constant $C$.
If $\xi$ is a Shilov boundary point of  $\Omega=\Omega_1\times\cdots\times \Omega_s$ with irreducible factors $\Omega_j$, 
its gradient norm is 
$$
\|\partial \varphi_\xi\|_{\omega}^2\equiv \sum_{j=1}^s r_jc_j
\quad\text{ on } \,\Omega,
$$
where $r_j$ and $c_j$ are the rank and genus of $\Omega_j$, respectively.
\end{lemma}
\begin{proof}
    Since $z\mapsto K(z,\overline\xi)$ is holomorphic and nowhere vanishing on $\Omega$, the function $\log|K(z,\overline\xi)|^2$ is pluriharmonic, and hence $\sqrt{-1}\partial\overline\partial \varphi_\xi = \omega$. 
    By the transformation formula of the Bergman kernel with respect to the automorphism group, we have
    \begin{equation}\nonumber
        \begin{aligned}
            \varphi_\xi(\gamma(z))
            &= \log\frac{K(\gamma(z),\overline{\gamma(z)})}{|K(\gamma(z),\overline\xi)|^2} 
            = \log\frac{K(z,\overline z) |J_\gamma(z) \overline{J_\gamma(\gamma^{-1}(\xi))}|^2}{|K(z,\overline{\gamma^{-1}(\xi)} )|^2|J_\gamma(z)|^2} \\
            &= \log\frac{K(z,\overline z)}{|K(z,\overline{\gamma^{-1}(\xi)})|^2} +2\log |J_\gamma(\gamma^{-1}(\xi))| \\
            &= \varphi_{\gamma^{-1}(\xi)}(z) + C
        \end{aligned}
    \end{equation}
    where $C$ is a real constant. 
    
    Let $\xi$ be a Shilov boundary point of $\Omega$ and $\gamma\in\Isot_\xi$ where $\Isot_\xi$ denote the set of automorphisms of $\Omega$ fixing $\xi$. 
    Then we have $\varphi_\xi\circ \gamma = \varphi_\xi +C$ and we obtain $\partial(\varphi_\xi \circ \gamma) = \partial\varphi_\xi$.  
On the other hand, since $\gamma$ is a holomorphic isometry of the Bergman metric, we obtain
    \begin{equation}\nonumber
    \|\partial(\varphi_\xi(\gamma(z)))\|_{\omega} 
        = \|(\partial\varphi_\xi)(\gamma(z)) \circ d\gamma(z)\|_{\omega} 
        = \|\partial\varphi_\xi \|_{\omega} (\gamma(z)).
    \end{equation}
    Therefore, we obtain 
    $$ \|\partial\varphi_\xi \|_{\omega}(z) = \|\partial\varphi_\xi \|_{\omega} (\gamma(z)). $$
    Since $\Isot_\xi$ acts transitively on $\Omega$ (\cite{KW65B}), the function $z \mapsto \|\partial \varphi_\xi\|_{\omega}(z)$ is constant on $\Omega$. 
    Since $\partial\psi(0)=0$ for $\psi(z)=\log K(z,\overline z)$, we have
    $$
    \|\partial\varphi_\xi\|_{\omega}(z) 
    = \|\partial\varphi_\xi\|_{\omega}(0)
    = \|\partial \log K(z,\overline\xi)|_{z=0}\|_{\omega}.
    $$

    Assume that $\Omega$ is irreducible.
    Let $\Delta^r\subset \Omega$ be a maximal totally geodesic polydisc in $\Omega$ such that $(1,\ldots, 1)\in \partial\Delta^r$ corresponds to $\xi$.
    Then since 
    \begin{align*}
        \partial \log K(z,\overline\xi)|_{z=0}
        = \frac{c_\Omega}{2}\sum_{j=1}^r\partial \log K_{\Delta_j} (0,1) =c_\Omega \sum_{j=1}^rdz_j,
    \end{align*}
    where $\Delta_j$ denotes the $j$-th factor of $\Delta^r$ and $dz_j$ denotes its coordinate $(1,0)$ vector on $\Delta_j$, 
    we obtain 
    $$\|\partial \log K(z,\overline\xi)|_{z=0}\|_{\omega}^2
    =r c_\Omega,
    $$
    where $r$ and $c_\Omega$ denote the rank and genus of $\Omega$, respectively.
    For reducible $\Omega=\Omega_1\times\cdots\times\Omega_s$ with irreducible factor $\Omega_j$, 
    we obtain $
    \|\partial\varphi_\xi\|^2_{\omega}
    \equiv\sum_{j=1}^s r_j c_j.
    $
\end{proof}

For a real function $u$ on $\Omega$ we denote by $\nabla_g u$ its $(1,0)$-gradient with respect to the Bergman metric $g$, that is, 
\begin{equation}\label{definition of gradient}
    g_z(\nabla_g u,\overline v)=\overline\partial u(\overline v)
\end{equation}
for all $v\in V$. 
For a holomorphic function $F$ on $\Omega$ we denote by $\nabla_E F(z)\in\overline V$ its gradient with respect to $g_0$, that is, 
$$
\partial F(z)(v)=g_0(v,\nabla_E F(z))
$$ for all $v\in V$.

\begin{lemma} \label{cal for prescribed potential}
    Let $\psi(z) := \log K(z, \overline{z})$ and $F(z) := -\log K(z,\overline \xi)$ for some $\xi \in \overline{\Omega}$. Then we have the following.
    \begin{enumerate}
        \item \label{grad logK} 
        $\nabla_g \psi(z) = z - Q(z)\overline{z}$.
        
        \item \label{norm of logK} 
        $\|\partial \psi(z)\|^2_\omega = g_0(z, \overline{z})$.
        
        \item \label{Euclidean Gradient of F} 
        $\nabla_E F(z) = -\overline{\xi}^z$, and in particular, $\nabla_E F(0) = -\overline{\xi}$.
    \end{enumerate}
\end{lemma}
\begin{proof}
    {\bf \eqref{grad logK}}
    Since the left hand side equation of \eqref{definition of gradient} is
    \begin{equation}\nonumber
    \begin{aligned}
        g_z(\nabla_g \psi,\overline v) (z)
        &= g_0 \left(B(z,\overline z)^{-1} \nabla_g \psi ,\overline v\right)
        =\Tr D \left( B(z,\overline z)^{-1} \nabla_g \psi, \overline v\right)
    \end{aligned}
    \end{equation}
and the right hand side equation of \eqref{definition of gradient} is
    \begin{equation}\nonumber
    \begin{aligned}
         \bar\partial\psi(\overline v)
        &=- \overline\partial \log \det B(z,\overline  z)(\overline v)\\
        &= -\Tr \left(B(z,\overline  z)^{-1} \overline\partial_{\overline v} B(z,\overline z)\right)\\
        &=-\Tr \left(B(z,\overline z)^{-1} \overline\partial_{\overline v} \left(Id - D(z,\overline z) + Q(z)\overline{Q(z)}\right)\right)\\
        &=\Tr \left(B(z,\overline  z)^{-1} \left( D(z,\overline v) - Q(z)\overline{Q(z,v)}\right)\right)\\
        &=\Tr D(z^{\overline z}, \overline v)
    \end{aligned}
    \end{equation}
by \eqref{shift}, we obtain 
$$
\nabla_g \psi 
= B(z,\overline z) z^{\overline z}
= z-Q(z)\overline z,
$$
by the definition of the quasi-inverse. This proves \eqref{grad logK}.

    {\bf \eqref{norm of logK}}
   Write $z=\sum_{j=1}^r\lambda_j e_j$ for some frame $\{e_1,\ldots, e_r\}$ of $V$ and $\lambda_j\in\mathbb C$. 
    By \eqref{operators_eigenvalues}, we have
    \begin{equation}\nonumber
    \begin{aligned}
        \|\partial\psi(z)\|^2_\omega 
        &= g_z(\nabla_g \psi, \overline {\nabla_g\psi}) 
        = g_0(B(z,\overline z)^{-1} (z-Q(z)\overline z ), \overline {z-Q(z)\overline z})\\
        &=g_0\left( \sum_{i=1}^r \frac{\lambda_i}{1-|\lambda_i|^2} e_i, \sum_{i=1}^r  \overline \lambda_i(1-|\lambda_i|^2)\overline e_i\right)\\
        &= \sum_{i=1}^r  |\lambda_i|^2g_0(e_i,\overline e_i)=g_0(z,\overline z).
        \end{aligned}
    \end{equation}

      {\bf \eqref{Euclidean Gradient of F}}
      The proof is similar to that of \eqref{grad logK}. We have
      \begin{equation}\nonumber
          \begin{aligned}
              -\partial \log K(z,\overline\xi)(v)
              &= \partial \log \det B(z,\overline\xi)(v)
              \\
              &= \Tr\left(B(z,\overline \xi)^{-1}\partial_v(Id-D(z,\overline \xi)+Q(z)\overline{Q(\xi)})\right)\\
              &= \Tr\left(B(z,\overline\xi)^{-1}(-D(v,\overline\xi)+Q(z,v)\overline{Q(\xi)})\right)\\
              &= -\Tr D(v,\overline\xi^z)
              = g_0(v,-\overline \xi^z).
          \end{aligned}
      \end{equation}
      
          This implies that $\nabla_E F(z) = -\overline\xi^z$.
\end{proof}

\subsection{Proof of Theorem~\ref{main1}}
Let $\psi(z)= \log K(z,\overline z)$ and $C>0$ be the constant such that $\|\partial\varphi\|^2_{\omega}\equiv C$.
Since $\varphi-\psi$ is pluriharmonic on $\Omega$, there exists a holomorphic function $f\colon\Omega\to\mathbb C$ such that $$\varphi(z) = \psi(z) + f(z) + \overline{f(z)}.$$
Then by Lemma~\ref{cal for prescribed potential} we obtain
\begin{equation}\label{constant gradient norm}
    \begin{aligned}
        C &= \|\nabla_g\varphi\|^2_\omega 
        = \|\nabla_g\psi + \nabla_g \overline f\|^2_\omega\\
        &=\|\nabla_g\psi\|^2_\omega + 2\re  g_z(\nabla_g \overline f, \overline {\nabla_g\psi}) + \|\nabla_g \overline f\|^2_\omega\\
        &= g_0(z,\overline z) 
        + 2\re g_0(z-Q(z)\overline z, {\nabla_E}  f)
        + g_0\left(B(z,\overline z)^{-1} \nabla_g\overline f, \overline{\nabla_g \overline f} \right)\\
        &= g_0(z,\overline  z) 
        + 2\re g_0(z-Q(z)\overline z, {\nabla_E}  f)
        + g_0\left(B(z,\overline z)\overline{\nabla_E f}, {\nabla_E f}\right).
    \end{aligned}
\end{equation}
Define 
$$
G(\overline{w}) := \overline{f}(\overline{w})
$$
and $$
U(z):=\nabla_E f\in \overline V,\quad 
V(\overline{z}) := \overline{U(z)}\in V.
$$
By~polarization of the equation~\eqref{constant gradient norm}, we obtain
\begin{equation}\label{polarization}
    \begin{aligned}
        C 
        = g_0(z, \overline w) 
        &+ g_0 \left( z - Q(z)\overline{w}, U(z) \right) \\
        &+ g_0 \left( V(\overline{w}), \overline w - \overline Q(\overline w)z \right) 
        + g_0 \left( B(z,\overline w)V(\overline w), U(z)\right).
    \end{aligned}
\end{equation}
Define a complex antilinear operator $L\colon \overline V \to V$ given by 
$$
L(\overline{v}) := \partial_{\overline{w}} V(0)\cdot \overline v,
$$
and let $$c:=V(0).$$
Since $L(\overline{z})$ is the conjugate of complex Hessian of $f$ evaluated at the origin, it is a symmetric map, that is,   $g_0(L(\overline v),\overline w) = g_0(\overline v, L( \overline w))$.

By differentiating \eqref{polarization} in $\overline w$ at $\overline w=0$ and taking dot product with a vector $\overline v\in \overline V$, we obtain 
\begin{equation}\label{bar partial polarization}
    \begin{aligned}
        0 &= g_0(z,\overline  v) 
        - g_0(Q(z)\overline{v}, {U(z)}) 
        + g_0(c,\overline  v) +g_0(L(\overline v), U(z)) - g_0(D(z,\overline v)c, U(z)).
    \end{aligned}
\end{equation}
By~\eqref{adjoint}, 
\begin{equation}\nonumber
    \begin{aligned}
        g_0(D(z,\overline v)c, U(z)) 
        &= g_0(c, \overline{D(v,\overline z)\overline{U(z)}})\\
&= g_0(c,\overline{D(\overline{U(z)},\overline z) v})=g_0(D(z,U(z))c, \overline v)
    \end{aligned}
\end{equation}
and \eqref{bar partial polarization} is equal to 
\begin{equation}\nonumber
    0= g_0\left(z - Q(z)U(z) +c +L U(z) -D(z, U(z)) c, \overline v\right)
\end{equation}
for any $v\in V$.
Since $g_0$ is nondegenerate, we obtain
\begin{equation}\label{equation determining U}
    \left( Q(z)-  L + Q(z,c)\right)U(z)=z+c.
\end{equation}

Denote \begin{equation}\label{Taylor expansion of U}
U(z) = \sum_{k=0}^\infty U_k(z)
\end{equation}
where $U_k(z)$ is the $k$-th degree homogeneous polynomial in $z$. 
Then $U(0) = \overline{V(0)} = \overline{c}$ and $U_1(z) = \overline{L(\overline{z})}$.

Substituting \eqref{Taylor expansion of U} in \eqref{equation determining U} yields
   \begin{numcases}{}
  -L(\overline{c}) = c, & for the $0$th term, \label{0 term}\\
  L\,\overline{L(\overline{z})} = \{z\,\overline{c}\,c\} - z, & for the $1$st term. \label{1 term}
\end{numcases}
    Evaluating \eqref{1 term} at $z=c$ gives 
    \begin{equation}\label{combined equation}
    L \overline{L(\overline{c})} = \{c \overline{c} c\} - c.
    \end{equation}
    By \eqref{0 term},  
    $$
     L \overline{L(\overline{c})} 
     =- L(\overline c) =c.
    $$
    As a result, 
    $$ c = \{c\overline c c\} - c . $$
    This implies that $c$ is a tripotent, that is,  $Q(c)\overline c = c$.

By the symmetry of $L$ we have
\begin{equation}\label{positive}
    g_0 ( L\overline{L(\overline z)}, \overline z) 
= g_0 (L(\overline z), \overline{L(\overline z)})\geq 0.
\end{equation}
On the other hand, by \eqref{1 term} we have $$
L\,\overline{L(\overline{z})} = \{z\,\overline{c}\,c\} - z
= (D(c, \overline c)-\Id)z.
$$
Hence for any $z\in V_0(c)$, we have $L\overline{L(\overline z )} =-z$,
and $g_0(L\overline{L(\overline z )}, \overline z) = -g_0(z,\overline z)$.
By \eqref{positive}, $V_0(c)=\{0\}$ implying $c$ is a maximal tripotent.

%    Let $\Omega= \Omega_1\times\cdots\times\Omega_s$ be the bounded symmetric domain with irreducible factor  $\Omega_j$  with genus $c_j$ and rank $r_j$.
 %   Since $c$ is a maximal tripotent, it admits a spectral decomposition $c = \sum_{j=1}^s(e_{j1}+\cdots + e_{jr_j})$ for some orthogonal primitive tripotents $e_{j1},\cdots, e_{jr_j}$ of $\Omega_j$. Evaluating the flat metric yields
  %  $$
    %g_0(c,\overline c) = \Tr D(c,\overline c) = \sum_{j=1}^s r_j c_j.
    %$$

\begin{lemma}\label{function xi}
There exists a unique map $\xi\colon\Omega\to \text{Shil}(\Omega)$ such that $$
\partial \varphi(a) = \partial\varphi_{\xi(a)}(a) \text{ for any } a\in \Omega.
$$
\end{lemma}
\begin{proof}
    Let $a\in\Omega$ and $I_a\in\Aut(\Omega)$ be an automorphism satisfying  $I_a(0)=a$,  and $I_a\circ I_a =id$. 
    Note that $I_a$ is real-analytic in $a$.
    Since $\varphi\circ I_a$ is also a K\"ahler potential with constant gradient norm, the vector $\nu:=\overline{\nabla_E(\varphi\circ I_a) (0)}$ is a maximal tripotent by the above argument. 
    Since the set of maximal tripotents is the Shilov boundary of $\Omega$, by Lemma~\ref{cal for prescribed potential} we have
    \begin{equation}\label{with I_a}
    \partial(\varphi\circ I_a)(0)=\partial \varphi_\nu (0).
    \end{equation}
    Define 
    $$
    \xi(a) := I_a(\nu).
    $$
    Then by Lemma~\ref{potential with constant gradient} we have 
    $$
    \varphi_{\xi(a)} = \varphi_{I_a(\nu)} = \varphi_\nu\circ I_a + C_0
    $$
    for some constant $C_0$,
    and therefore we have
    $$
    \varphi_{\xi(a)}\circ I_a = \varphi_\nu +C_0.
    $$
    Then by \eqref{with I_a},
    $$
    \partial( \varphi_{\xi(a)}\circ I_a)(0) = \partial\varphi_\nu(0)
    = \partial(\varphi\circ I_a)(0).
    $$
    Since $\partial I_a(0)$ is nondegenerate, we obtain $\partial \varphi = \partial \varphi_{\xi(a)}$. This proves the existence part of the lemma. Moreover, $\xi$ is a smooth map, since $\nu$ and $I_a$ depend smoothly on $a$.

    Suppose that for $\zeta_1$ and $\zeta_2$ in the Shilov boundary of $\Omega$, we have $\partial\varphi_{\zeta_1}(a) = \partial\varphi_{\zeta_2}(a)$.
    By definition, we have 
    \begin{equation}\label{equal}
        \partial\log K(z,\overline \zeta_1) |_{z=a} = \partial\log K(z,\overline \zeta_2)|_{z=a}.
    \end{equation}
    Let $I_a$ be an involution of $\Omega$ such that $I_a(0)=a$.
    By pullback of the equation ~\eqref{equal} by $I_a^{-1}$, we obtain
    \begin{equation}\label{pullback}
        \partial \log K(I_a^{-1}(z),\overline\zeta_1)|_{z=0}
        =\partial \log K(I_a^{-1}(z), \overline \zeta_2)|_{z=0}.
    \end{equation}
    By the transformation formula of the Bergman kernel, the left hand side of \eqref{pullback} is 
    \begin{equation}\nonumber
    \begin{aligned}
        \partial \log K(I_a^{-1}(z),\overline\zeta_1)|_{z=0}
        &= \partial\log\left(K(z,\overline{I_a(\zeta_1)})JI_a(0) \overline{ JI_a(\zeta_1)}
        \right)|_{z=0}\\
        &= \partial\log K(z,\overline{I_a(\zeta_1)})|_{z=0} + \partial\log JI_a(z)|_{z=0} .
    \end{aligned}
    \end{equation}
    By applying the same method to the right hand side of \eqref{pullback}, we obtain 
    $$
    \partial\log K(z,\overline{I_a(\zeta_1)})|_{z=0} 
    =\partial\log K(z,\overline{I_a(\zeta_2)})|_{z=0},
    $$
    By Lemma~\ref{cal for prescribed potential}~\eqref{Euclidean Gradient of F}, we have 
    $$
    I_a(\zeta_1)=I_a(\zeta_2).
    $$
    Since every automorphism of $\Omega$ extends diffeomorphically to the boundary, we have $\zeta_1=\zeta_2$. 
    This implies that the map $\xi(a)$ is unique.
\end{proof}

By Lemma~\ref{function xi} and $\partial\varphi = \partial\psi + \partial f$, we have 
$$
\partial f (a)= -(\partial_z\log K)(a,\overline{\xi(a)}),
$$
for all $a\in \Omega$.
By taking $\overline\partial$ in $a$, we obtain 
\begin{equation}\nonumber
    0=\overline \partial\partial f 
    = -\overline\partial \left\{ (\partial_z\log K)(a,\overline{\xi(a)})\right\}
    =-(\overline\partial_w\partial_z \log K)(a,\overline{\xi(a)}) \overline{\partial\xi(a)}.
\end{equation}
By~Lemma~\eqref{nondegenerate},  $\partial \xi(a)$ identically vanishes, which implies that the map $\xi$ is anti-holomorphic. Since the image of $\xi$ belongs to the Shilov boundary, $\xi(a)\equiv\xi_0$ for some $\xi_0$ in the Shilov boundary.
By Lemma~\ref{function xi}, we have $\partial \varphi = \partial\varphi_\xi$ for some $\xi$ in the Shilov boundary of $\Omega$. Since $\varphi$ and $\varphi_\xi$ are real valued functions, we also have $\overline\partial\varphi = \overline\partial\varphi_\xi$, and 
hence $\varphi = \varphi_\xi$ up to an additive real constant.
By Lemma~\ref{potential with constant gradient}, for $\Omega = \Omega_1\times\cdots\times\Omega_s$ we have $\|\partial\varphi\|_\omega^2 = \sum_{j=1}^s r_jc_j$.
This completes the proof of Theorem~\ref{main1}

\section{Proof of Theorem~\ref{main2}}\label{Main2}
\begin{proposition}\label{affine vector fields}
    Let $\frak g_s$ be the Lie algebra of complete holomorphic vector fields on the Siegel domain $\mathcal{S}_e$. For $X \in \frak g_s$, $X\in \frak{aff}(\mathcal{S}_e)$ if and only if $(\re  X) \varphi_{\mathcal{S}_e} \equiv c$ for some real constant $c$, where 
    $$
    \varphi_{\mathcal{S}_e}(w) = \log K_{\mathcal{S}_e}(w,\overline w)
    $$
    is the canonical K\"ahler potential on $\mathcal{S}_e$.
\end{proposition}
\begin{proof}
    Suppose $X \in \frak{aff}(\mathcal{S}_e)$. Then its flow $\gamma_t = \exp(t \re  X)$ consists of affine automorphisms of $\mathcal{S}_e$. For any affine automorphism, the Jacobian determinant $J_{\gamma_t}(w)$ is a constant independent of $w$. 
    By the transformation formula of the Bergman kernel, we have
    $$ 
    K_{\mathcal{S}_e}(\gamma_t w, \overline {\gamma_t w}) |J_{\gamma_t}|^2 = K_{\mathcal{S}_e}(w,\overline w),
    $$
    and hence
    $$ 
    \varphi_{\mathcal{S}_e}(\gamma_t w) 
    = \varphi_{\mathcal{S}_e}(w) - \log |J_{\gamma_t}|^2. 
    $$
    Differentiating with respect to $t$ at $t=0$ gives
    $$ (\re  X) \varphi_{\mathcal{S}_e}(w) = -\left. \frac{d}{dt} \right|_{t=0} \log |J_{\gamma_t}|^2 = c, $$
    where $c$ is a real constant.

    Suppose $(\re  X) \varphi_{\mathcal{S}_e} \equiv c$ for some real constant $c$. 
    Let $C_\xi \colon \Omega \to \mathcal{S}_e$ be the Cayley transform from the circled bounded symmetric domain $\Omega$ to $\mathcal{S}_e$, which sends the Shilov boundary point $\xi$ to the point at infinity of $\mathcal S_e$. 
   Since we have
    \begin{equation}\nonumber
    K_{\mathcal{S}_e}(C_\xi(z), \overline{C_\xi(z)}) |J_{C_\xi}(z)|^2 = K_\Omega(z,\overline z)
    \end{equation}
    and the Jacobian $J_{C_\xi}(z)$ is proportional to $K_\Omega(z, \overline \xi)$ up to a non-zero constant factor, the pullback of the Siegel domain potential satisfies
    \begin{equation}\label{Cayley transform_Bergman kernel}
        C_\xi^* \varphi_{\mathcal{S}_e}(z) = \log\frac{K_\Omega(z,\overline z)}{|K_\Omega(z,\overline \xi)|^2} + C' 
    \end{equation}
    for some real constant $C'$. 
    
    Let $\widetilde{X} = (C_\xi^{-1})_* X$ be the pulled-back vector field on $\Omega$. 
    Then by \eqref{Cayley transform_Bergman kernel} and the assumption, we have
    $$ 
    (\re  \widetilde{X}) \left( \log\frac{K_\Omega(z,\overline z)}{|K_\Omega(z,\overline \xi)|^2} \right) \equiv c.
    $$
    Integrating this along the flow $\widetilde{\gamma}_t$ of $\widetilde{X}$, 
    we obtain
    \begin{equation}\label{Bergman kernels}
    \log\frac{K_\Omega(\widetilde{\gamma}_t(z),\overline {\widetilde{\gamma}_t(z)})}{|K_\Omega(\widetilde{\gamma}_t(z),\overline \xi)|^2} 
    = \log\frac{K_\Omega(z,\overline z)}{|K_\Omega(z,\overline \xi)|^2} + ct.
    \end{equation}
    By applying the Bergman kernel transformation to \eqref{Bergman kernels}, we obtain
    \begin{equation}\nonumber
    |K_\Omega(\widetilde{\gamma}_t(z), \overline \xi)|^2 |J_{\widetilde{\gamma}_t}(z)|^2 = e^{-ct} |K_\Omega(z,\overline \xi)|^2,
    \end{equation}
    which is equivalent to 
    \begin{equation}\nonumber
        |K_\Omega(z, \overline {\widetilde{\gamma}_t^{-1}(\xi)})|^2 
        |J_{\widetilde \gamma_t^{-1}}(\xi)|^2
    = e^{-ct} |K_\Omega(z,\overline \xi)|^2.
    \end{equation}
    By the polarization in $z$, we obtain
    \begin{equation}\nonumber
        K_\Omega(z, \overline {\widetilde{\gamma}_t^{-1}(\xi)})
        K_\Omega(\widetilde{\gamma}_t^{-1}(\xi), \overline w)
        |J_{\widetilde \gamma_t^{-1}}(\xi)|^2
    = e^{-ct} K_\Omega(z,\overline \xi)K_\Omega(\xi, \overline w).
    \end{equation}
    At $w=0$, we obtain 
    \begin{equation}\label{polarization w=0}
        K_\Omega(z, \overline {\widetilde{\gamma}_t^{-1}(\xi)})
        |J_{\widetilde \gamma_t^{-1}}(\xi)|^2
    = e^{-ct} K_\Omega(z,\overline \xi).
    \end{equation}
    Here, we used $K_\Omega(z,0)=K_\Omega(0,0)$ for the circled domain $\Omega$.
   At $z=0$, we obtain $|J_{\widetilde \gamma_t^{-1}}(\xi)|^2
    = e^{-ct} $ and the equation~\eqref{polarization w=0} yields
    \begin{equation}\nonumber
        K_\Omega(z, \overline {\widetilde{\gamma}_t^{-1}(\xi)})
    = K_\Omega(z,\overline \xi).
    \end{equation}
    By Lemma~\ref{cal for prescribed potential}~\eqref{Euclidean Gradient of F} at $z=0$, this implies $\xi = \widetilde\gamma_t^{-1}(\xi)$ and hence $\gamma_t$ is an affine automorphism for each $t$, since the stabilizer of a Shilov boundary point $\xi$ corresponds to the affine automorphism of the Siegel domain whose infinity maps to $\xi$, \cite{KW65B}.
    As a result, $X\in\frak{aff}(\mathcal S_e)$.
\end{proof}
\begin{remark}
    For the unit ball, Proposition~\ref{affine vector fields} is proved in \cite[Proposition~5.1(2)]{LS24}.
\end{remark}

\subsection{Proof of Theorem~\ref{main2}~\eqref{normal form}}

Let $\Omega$ be an irreducible bounded symmetric domain.
    Let $D$ be an affine homogeneous domain biholomorphic to $\Omega$ and let $H\colon D\to \Omega$ be a biholomorphism between them.
    Let $\varphi_D(\zeta):= \log K_D(\zeta, \overline\zeta)$, where $K_D$ is the Bergman kernel of $D$. 
    Since $D$ is affine homogeneous, $\varphi_D$ has constant gradient norm with respect to the Bergman metric of $D$. 
    Moreover, $(\re Y)\varphi_D$ is constant for every $Y\in\frak{aff}(D)$, by the first part of the proof of Proposition~\ref{affine vector fields}.
    Since $H$ is an isometry with respect to the Bergman metrics, $\varphi_D\circ H^{-1}$ also has constant gradient norm on $\Omega$. By~Theorem~\ref{main1},
    \begin{equation}\label{D_xi}
        \varphi_D \circ H^{-1}= \varphi_\xi +C
    \end{equation}
    for some Shilov boundary point $\xi$ of $\Omega$ and a constant $C\in\mathbb R$.
    Let $\mathcal S_\xi$ be the corresponding Siegel domain of the second kind biholomorphic to $\Omega$, which maps $\xi$ to infinity. Let $C_\xi\colon \Omega\to \mathcal S_\xi$ be the Cayley transformation.

    We claim that $G:=C_\xi\circ H \colon D\to \mathcal S_\xi$ preserves the affine automorphisms, that is,  $\frak h:=G_* \frak{aff}(D)\subset \frak{aff}(\mathcal S_\xi)$.
    By~Proposition~\ref{affine vector fields} it suffices to show that for every $Y\in\frak{aff}(D)$  
    \begin{equation}\label{equiv_preserving affine}
    (\re G_* Y)\varphi_{\mathcal S_\xi} \equiv c
    \end{equation}
    for some constant $c$.
    By~\eqref{Cayley transform_Bergman kernel} and \eqref{D_xi}
    \begin{equation}\nonumber
        \begin{aligned}
        (\re G_*Y)\varphi_{\xi}\circ G
             &= (\re H_*Y)(\varphi_{\mathcal S_\xi}\circ C_\xi)\circ H\\
              &=  (\re H_*Y)\varphi_\xi\circ H
              = (\re Y)\varphi_D
        \end{aligned}
    \end{equation}
    and as a result \eqref{equiv_preserving affine} holds.

    Since the Lie subgroup corresponding to $\frak h$ acts affinely and  transitively on $\mathcal S_\xi$, by Lemma~\ref{g-}, $\frak g_-\subset \frak h$. Let $E=\left(z_2, \frac{1}{2} z_1 \right)$ be the Euler vector field of $\mathcal S_\xi$. Then $E$ can be written as 
    $$
    E = E_{\frak h} + E_0\in 
    \frak{aff}(\mathcal S_\xi) = \frak h + \frak k\cap \frak{aff}(\mathcal S_\xi),
    $$ where $\frak k$ is the Lie algebra of the isotropy subgroup at the reference point $p$ of $\mathcal S_\xi$.
    Since $E_0\in \frak g_0$, it is of the form $$
    E_0(z) = (L_2z_2, L_1z_1).
    $$
    Since $E_0$ lies in the Lie algebra of the compact group $K_p$, the linear maps $L_2$ and $L_1$ are semisimple with purely imaginary eigenvalues.
    This implies that 
    $$
    E_{\frak h} = E-E_0 = \left( (\Id_2-L_2)z_2, \left(\frac{1}{2}\Id_1 -  L_1\right)z_1\right),
    $$
    where $\Id_i$ is the identity map of $V_i(e)$,
    and hence the operator $$
    I_E := \bigg(\Id_2 -L_2, \frac{1}{2}\Id_1 - L_1 \bigg)
    $$ 
    has eigenvalues whose real parts are $1$ on $V_2(e)$ and $\frac{1}{2}$ on $V_1(e)$.

    In what follows, we will determine the form of $P:= G^{-1}\colon \mathcal S_\xi\to D$ is affine. 

    Let $X_a=(a,0)$ be the holomorphic vector field corresponding to $a\in X$.
    Denote by
    \begin{equation}\label{vf setting}
    \widehat{E_{\frak h}}(w):=P_* E_{\frak h} = A w + b,\quad
    \text{ and } \quad 
    \widehat{X}_a(w) := P_* X_a= M_a w + b_a
    \end{equation}
    Notice that $a\mapsto M_a$ is $\mathbb R$-linear for $a\in X$. For
$a=x+\sqrt{-1}\,y\in V_2(e)$ with real $x,y\in V_2(e)$, we set
$M_a:=M_x+\sqrt{-1}\,M_y$.  By~\eqref{vf setting}, we have
    \begin{align}
        \partial P_z\left(E_{\frak h}(z)\right) 
        &= A P(z) + b,\label{eqn:euler_push} \\
        \partial P_z(a) 
        &= M_a P(z) + b_a.
        \label{eqn:trans_push}
    \end{align}
    By differentiating these equations with respect to $z$ along an arbitrary tangent vector $v \in V\cong\mathbb{C}^n$, we obtain 
    \begin{align}
        \partial^2 P_z(E_{\frak h}(z), v) + \partial P_z(I_E(v)) 
        &= A \partial P_z(v),\label{Euler} \\
        \partial^2 P_z(a, v) 
        &= M_a \partial P_z(v) ,\label{translation}
    \end{align}
    where $\partial^2 P$ denotes the complex Hessian of $P$.
    Since $\partial^2P_z(a,v)$ is complex linear in
$a$, \eqref{translation} holds for all $a\in V_2(e)$.

    At $z=(z_2,0)$, by substituting $a = (\Id_2 - L_2)z_2$ into \eqref{translation} and combining it with \eqref{Euler}, we obtain
    $$ 
    M_{(\Id_2-L_2)z_2} \partial P_{(z_2, 0)}(v) + \partial P_{(z_2, 0)}(I_E v) 
    = A \partial P_{(z_2, 0)}(v).
    $$
    As $\partial P_z $ is nondegenerate, we obtain
    \begin{equation}\label{determine E}
        \partial P_{(z_2,0)}I_E(\partial P_{(z_2,0)})^{-1} = A- M_{(\Id_2-L_2)z_2}.
    \end{equation}
Let $m$ be the minimal polynomial of $I_E$. Since $I_E$ is diagonalizable, $m$ has simple roots. Then $m(A-M_{(\Id_2 - L_2)z_2})=0$ for all $z_2$ in an open subset of $V_2(e)$. The left hand side is a polynomial in $z_2$, and hence it vanishes identically. Putting $z_2=0$, we have $m(A)=0$. This implies that $A$ is diagonalizable, and by \eqref{determine E} it has the same eigenvalues as $I_E$.

For each  $a\in X$, by
\begin{equation}
    \begin{aligned}
        [E_{\frak h}, X_a] &= \partial X_a (E_{\frak h}) - \partial E_{\frak h} (X_a)\\
&= -I_E(X_a) = -\left((\Id_2 - L_2)a,0\right)= -X_{(\Id_2 - L_2)a},
    \end{aligned}
\end{equation}
we obtain $$
[\widehat E_{\frak h}, \widehat X_a] = - \widehat X_{(\Id_2 - L_2)a} ,
$$
 since $L_2$ preserves $X$ and $P_*$ preserves Lie brackets.
By
    \begin{equation}\nonumber
    \begin{aligned}
        [\widehat E_{\frak h}, \widehat X_a] 
        &= \partial\widehat X_a (\widehat E_{\frak h}) - \partial \widehat E_{\frak h} (\widehat X_a)
        = (M_aA -AM_a)w + M_ab -Ab_a, 
    \end{aligned}
\end{equation}
we have 
\begin{equation}\label{bracket relation}
    (M_aA -AM_a)w + M_ab -Ab_a
    =-M_{(\Id_2 - L_2)a}w-b_{(\Id_2 - L_2)a}.
\end{equation}
Comparing first order terms in $w$, we have
\begin{equation}\label{first}
    [A, M_a] = M_{(\Id_2 - L_2)a}.
\end{equation}
Consider a complex linear operator $T\colon V_2(e)\to \frak{gl}(V)$ defined by $T(a)=M_a$. 
Then \eqref{first} is equal to 
$$
\ad_A\circ T = T\circ (\Id_2 - L_2).
$$
If $T\neq 0$, there exists an eigenvector $a$ of $\Id_2 - L_2$ with eigenvalue $\mu$ satisfying $\re \mu =1$ and $T(a)\neq 0$.
Therefore, $\ad_A\circ T(a) =\mu T(a)$. 
However, the eigenvalues of $\ad_A$ are the differences of the eigenvalues of $A$, and their real parts belong to $\{0,\pm\frac12\}$. This is a contradiction, and hence $M_a=0$ for any $a$.

By~\eqref{determine E}, we have $ \partial P_{(z_2,0)}I_E(\partial P_{(z_2,0)})^{-1} = A$.
After composing $P$ with an affine transformation of $\mathbb C^n$, which replaces $D$ by an affinely equivalent domain, we may assume that 
$$
P((a_0,0))=(a_0,0)
\quad\text{ and } \quad\partial P_{(a_0,0)} =\Id
$$ 
at a reference point $(a_0,0)\in \mathcal S_\xi$. Then we have 
$$
A=I_E.
$$
    By substituting $M_a = 0$ into \eqref{translation}, we obtain
    \begin{equation}\label{(z_2, V)=0}
    \partial^2 P_z(a, v) = 0 \quad \text{for all } a \in V_2(e) \text{ and } v \in V.
    \end{equation}
   This implies that $\partial P_z$ only depends on $z_1\in V_1(e)$.
Set  $$\partial P_z=\partial P_{z_1}:= \sum_{k=0}^\infty R_k(z_1),
$$
with $R_0 = \partial P_{(a_0,0)} = \Id$,
where $R_k$ is homogeneous of degree $k$.

For fixed nonnegative integer $k$, 
let $\Pi_k$ be the vector space of $k$-th homogeneous polynomial maps of degree $k$ from $ V_1(e)$ to $\End(V)$. 
Then $\Pi_k$ is finite dimensional and $R_k\in \Pi_k$.
Define a linear map $\mathcal T_k\colon \Pi_k\to \Pi_k$ by 
\begin{equation}\nonumber
    \mathcal T_k \Phi (z_1) = \partial \Phi (z_1) \left(\left(\frac{1}{2}\Id - L_1\right)z_1\right) + \Phi(z_1)I_E - I_E\Phi(z_1).
\end{equation}
Then \eqref{Euler} and \eqref{(z_2, V)=0} give
\begin{equation}\label{0 eigenvalue}
\mathcal T_k R_k=0.
\end{equation}
\begin{lemma}\label{lem:Tk}
Let $f_1,\dots,f_{n_1}$ be an eigenbasis of $\tfrac12\mathrm{Id}-L_1$ on $V_1(e)$, that is,  
$$(\tfrac12\mathrm{Id}-L_1)f_l=\mu_l f_l,$$ and write $z_1=\sum_{l=1}^{n_1}w_l f_l$.
Let $v_1,\dots,v_n$ be an eigenbasis of $V$ for $I_E$, that is,  $I_Ev_i=\lambda_i v_i$, and let
$e_{ij}\in\End(V)$ be given by $e_{ij}v_m=\delta_{jm}v_i$.
Then
$$
\dim_{\mathbb C}\Pi_k=\binom{n_1+k-1}{k}\,n^2,
$$
and the maps
$$
\pi_{\alpha,i,j}(z_1):=w^\alpha e_{ij},\qquad
w^\alpha=\prod_{l}w_l^{\alpha_l},\quad \alpha\in\mathbb Z_{\ge0}^{n_1},\ |\alpha|=k,\ 1\le i,j\le n,
$$
form a basis of $\Pi_k$ consisting of eigenvectors of $\mathcal T_k$:
$$
\mathcal T_k\pi_{\alpha,i,j}=(\alpha\cdot\mu+\lambda_j-\lambda_i)\,\pi_{\alpha,i,j}.
$$
\end{lemma}

\begin{proof}
Writing $\Phi=\sum_{i,j}\varphi_{ij}e_{ij}$, each $\varphi_{ij}$ is a homogeneous polynomial
of degree $k$ in $w$, and the monomials $w^\alpha$, $|\alpha|=k$, form a basis of such
polynomials. This gives the basis and the dimension. Since $(\tfrac12\mathrm{Id}-L_1)z_1$
has coordinates $\mu_lw_l$,
$$
\partial(w^\alpha)(z_1)\big((\tfrac12\mathrm{Id}-L_1)z_1\big)
=\sum_l\alpha_l\frac{w^\alpha}{w_l}\,\mu_lw_l=(\alpha\cdot\mu)\,w^\alpha,
$$
and $e_{ij}I_E-I_Ee_{ij}=(\lambda_j-\lambda_i)e_{ij}$.
\end{proof}

Since 
$$
\re(\alpha\cdot\mu+\lambda_j-\lambda_i)=\tfrac k2+\re\lambda_j-\re\lambda_i,
$$
and $\re\lambda_i\in\{1,\tfrac12\}$, the operator $\mathcal T_k$ is invertible for $k\ge2$. Hence $R_k=0$ for $k\ge2$, and $\ker\mathcal T_1$ is contained in the span of
those $w_le_{ij}$ with $v_j\in V_1(e)$ and $v_i\in V_2(e)$.
As a result, $R_1(z_1)V_1(e)\subset V_2(e)$ and $R_1(z_1)V_2(e)=0$.

By the above argument, we may write $P(z)$ as
$$ 
P(z) = \left(z_2 + \frac{1}{2}\Theta(z_1, z_1), z_1\right), 
$$
where $\Theta(u, v) = R_1(u)v$ is a symmetric complex bilinear map $V_1(e) \times V_1(e) \to V_2(e)$, symmetric since it is a second derivative of $P$.
Undoing the normalization, $P=A_0\circ\Phi_\Theta$ for an affine map $A_0$, and hence $H=C_\xi^{-1}\circ G=C_\xi^{-1}\circ\Phi_{-\Theta}\circ A_0^{-1}$. This is the normal form \eqref{normal form}, with $\Theta$ replaced by $-\Theta$, and this completes the proof of Theorem~\ref{main2}~\eqref{normal form}.

\subsection{Proof of Theorem~\ref{main2}~\eqref{iff U}}

The vector field $(C_\xi\circ H)^*U_\xi$ is affine if and only if $U_\xi\in G_*\frak{aff}(D)$. If $\Theta=0$, then $P$ is affine and $P_*U_\xi$ is affine. Conversely,
Now assume that $U_\xi(z)=(0,\sqrt{-1}z_1)\in G_*\frak{aff}(D)$ and let $\widehat{U} := P_* U \in \mathfrak{aff}(D)$. Since $A_0$ is affine, we may assume $P=\Phi_\Theta$. 
Then $\widehat U (w)$ is of a linear form, that is,  $\widehat{U}(w) = A_U w$ for some $A_U\in \frak{gl}(V)$. 
By $\partial P_z(U(z)) = \widehat{U}(P(z))$, we obtain
$$ 
\partial P_z(0, \sqrt{-1} z_1) = A_U \left(z_2 + \frac{1}{2}\Theta(z_1, z_1), z_1\right). 
$$
As the left hand side of the equation is  $$
(\Theta(z_1, \sqrt{-1} z_1), \sqrt{-1} z_1),
$$
comparing the $V_2(e)$-components shows that the coefficient of $z_2$ in $A_U$ vanishes, and then $\Theta(z_1,z_1)$ is linear in $z_1$. Hence $\Theta\equiv 0$, which proves Theorem~\ref{main2}~\eqref{iff U}.

\subsection{Proof of Theorem~\ref{main2}~\eqref{higher rank}}
Assume that $\Omega$ is irreducible and $\rank{\Omega}\geq2$. If $\Omega$ is of tube type, then $V_1(e)=\{0\}$ and $\Theta=0$. Hence we may assume that $\Omega$ is of non-tube type, and we may assume $P=\Phi_\Theta$ as above. Put $\frak h_0:=\frak g_0\cap G_*\frak{aff}(D)$.
{In a similar way}, for $U(z)=(U_2(z_2), U_1(z_{{1}}))\in{\frak h_0}$ and $P(z_2, z_1) = (z_2+\frac{1}{2}\Theta(z_1,z_1), z_1)$, we obtain the relation
\begin{equation}\label{lem:h0}
2\Theta(U_1(z_1), z_1) = U_2 \Theta(z_1, z_1).
\end{equation}
Since the corresponding subgroup of the Lie algebra $G_*\frak{aff}(D)$ in $\Aut(\mathcal S_\xi)$ acts transitively on $\mathcal S_\xi$, 
the corresponding Lie group of $\frak h_0$ acts transitively on ${\Lambda}$.

Let $H_0$ be the group generated by the pairs
$(M,N)=(e^{L_2},e^{L_1})$ with $(L_2z_2,L_1z_1)\in\mathfrak h_0$. Integrating
the identities of Lemma~\ref{lem:h0} along $t\mapsto(e^{tL_2},e^{tL_1})$,
every $(M,N)\in H_0$ satisfies
\begin{equation}\label{H_equiv}
  {M\Lambda=\Lambda},\qquad H(Nu,Nv)=M\,H(u,v),
\end{equation}
and \begin{equation}\label{Theta_equiv}
    \Theta(Nu,Nu)=M\Theta(u,u)
\end{equation}
for all $u,v\in V_1(e)$. Moreover, since ${\Lambda}$ is connected,
$  \{M:(M,N)\in H_0\}$ acts transitively on ${\Lambda}$.

\begin{lemma}\label{lem:peirce}
For every frame $c_1,\dots,c_r$ with $c_1+\cdots +c_r=e$,
$$
\Theta(V_{i0},V_{j0})\subset V_{ij}
$$ 
for all $i,j$. In particular, for
$u\in V_{10}$ there is $q(u)\in\mathbb C$ with $$
\Theta(u,u)=q(u)\,c_1,
$$ 
where $q$ is a complex quadratic form on $V_{10}$.
\end{lemma}

\begin{proof}
Let $|\cdot|$ be the norm on $X$ given by $|x|^2=\Tr(x^2)$, and extend it to a Hermitian norm on $V_2(e)=X+\sqrt{-1}X$ by $|z|^2=\Tr(z\bar z)$. The Peirce decomposition $V_2(e)=\bigoplus_{k\le l}V_{kl}$ is orthogonal for this norm, and hence $|[z]_{kl}|\le|z|$. For a real operator $A$ on $X$, its complex-linear extension to $V_2(e)$ has the same operator norm.
Let $y=\sum_it_ic_i\in\Lambda$ with $t_i>0$ and
a linear map $N_y\colon V_1(e)\rightarrow V_1(e)$ defined by 
$$
N_y:=\sum_i\sqrt{t_i}\,\pi_i,
$$
where $\pi_i\colon V_1(e)\to V_{i0}$ is the projection. 
Since $H(V_{i0},V_{j0})\subset V_{ij}$ and $\mathcal P(y^{1/2})$ acts on $V_{ij}$ by a multiplication of $\sqrt{t_it_j}$, we have
$$
H(N_yu,N_yu)=\mathcal P(y^{1/2})H(u,u).
$$
Let $(M,N)\in H_0$ be such that $Me=y$, and set
$$K:=\mathcal P(y^{-1/2})M\in \End(V_2(e)), \quad N_K:=N_y^{-1}N \in \End(V_1(e)).
$$ 
Since $\mathcal P(y^{-1/2})y=e$, we have $Ke=e$ and $K\Lambda=\Lambda$. Hence $K$
and $K^{-1}$ preserve the bounded open set $U:=\Lambda\cap(e-\Lambda)\subset X$, and therefore also the bounded open neighborhood $U-U:=\{x-x': x,x'\in U\}$ of $0$. 
Hence
\begin{equation}\label{ineq:K}
    \|K^{\pm1}\|_{\text{op}}\le c_0
\end{equation}
 for some constant $c_0>0$ which is independent of $y$ with respect to the operator norm $\|\cdot \|_{\text{op}}$ on $V_2(e)$. Here, $\|\cdot \|_{\text{op}}$ is defined with respect to $|\cdot |$.

Let $\|\cdot\|_H$ be the norm on $V_1(e)$ defined by $\|u\|_H^2 = \Tr H(u,u)$. It is well defined, since $H(u,u)\in \overline \Lambda\setminus\{0\}$ for any nonzero $u\in V_1(e)$.
By \eqref{H_equiv}, $N_K$ satisfies 
$$
H(N_Ku,N_Ku)=K\,H(u,u),
$$ 
and hence
\begin{equation}\nonumber
    \begin{aligned}
        \|N_Ku\|_H^2&=\Tr\bigl(K\,H(u,u)\bigr)
        \le\sqrt r\,|K\,H(u,u)|\\
        &\le\sqrt r\,\|K\|_{\text{op}}\,|H(u,u)|
        \le\sqrt r\,c_0\Tr H(u,u)
        =\sqrt r\,c_0\,\|u\|_H^2 .
    \end{aligned}
\end{equation}
Here, we used $\Tr x\le\sqrt r\,|x|$ for $x\in X$ and $|x|\le \Tr x$ for $x\in\overline\Lambda$. In the same way, 
\begin{equation}\label{ineq:N_K}
    \|N_K^{-1}u\|_H^2\le\sqrt r\,c_0\|u\|_H^2.
\end{equation}

Using \eqref{Theta_equiv}, we obtain
\begin{equation}\label{eq:scal}
  \Theta(N_yv,N_yv)=\mathcal P(y^{1/2})\tilde\beta(v),
\end{equation}
for $v\in V_1(e)$,
where $$
  \tilde\beta(v):=K\,\Theta(N_K^{-1}v,N_K^{-1}v).
  $$
  By \eqref{ineq:N_K} and \eqref{ineq:K}, we obtain
  $$
  |\tilde\beta(v)|\leq c_2\|v\|_H^2 
  $$
  for some constant $c_2>0$ which is  independent of $y$.

Write $v=\sum_jv_j$ with $v_j\in V_{j0}$, and $[\,\cdot\,]_{kl}$ for the
$V_{kl}$-component. Fix $m$, let $t_m=t$ and $t_i=1$ for $i\neq m$, and
write $n(S)=\#\{s\in S: s=m\}$ for a pair $S$ of indices. By
\eqref{eq:scal},
$$
  \sum_{i,j}t^{\,n(\{i,j\})/2}\,[\Theta(v_i,v_j)]_{kl}
  =t^{\,n(\{k,l\})/2}\,[\tilde\beta(v)]_{kl}.
$$
Letting $t\to0$ and $t\to\infty$, the coefficient of $t^{p}$ on the left
vanishes for every $p\neq n(\{k,l\})/2$. Replacing $v_i$ by $s_iv_i$
($s_i\in\mathbb C$) separates the multihomogeneous parts, and hence
$[\Theta(v_i,v_j)]_{kl}=0$ whenever $n(\{i,j\})\neq n(\{k,l\})$. As $m$ is
arbitrary, $[\Theta(v_i,v_j)]_{kl}=0$ unless $\{i,j\}=\{k,l\}$.
\end{proof}

\begin{lemma}\label{lem:key}
For every frame $c_1,\dots,c_r$ with $c_1+\cdots +c_r=e$,  $u\in V_{10}$ and $a\in A_{12}$,
$$
  \Theta\bigl(u,\rho(a)u\bigr)=\tfrac12\,q(u)\,a ,
$$
where $q$ is the complex quadratic form in Lemma~\ref{lem:peirce}.
\end{lemma}
\begin{remark}
    We need $\Omega$ to have $\rank \geq 2$ for this step.
\end{remark}
\begin{proof}
Since both sides are linear in $a$, we may assume
$|a|=2$, that is, \ $a^2=c_1+c_2$ by \eqref{A12}.
For $\theta\in\mathbb R$, put
$$
  c_1(\theta)=\cos^2\theta\,c_1+\sin^2\theta\,c_2+\sin\theta\cos\theta\,a,
  \quad c_2(\theta)=c_1+c_2-c_1(\theta).
$$
Using $c_i a=\tfrac12a$ and $c_1 c_2=0$, 
one checks
$c_1(\theta)^2=c_1(\theta)$. Moreover, we have $c_2(\theta)^2 =c_2(\theta)$ and $c_1(\theta)c_2(\theta)=0$. As a consequence, 
$c_1(\theta),c_2(\theta),c_3,\dots,c_r$ is again a frame with sum $e$.

For $u\in V_{10}$, put $w:=\rho(a)u\in V_{20}$. Then, since $\rho(c_j)$ is a projection onto $V_{0j}$ and $u\in V_{10}$, we obtain
\begin{align}\label{eq1:theta frame}
     \rho(c_1(\theta))u&=
     \rho(\cos^2\theta\,c_1+\sin^2\theta\,c_2+\sin\theta\cos\theta\,a)u\\
     &=\cos^2\theta\,u+\sin\theta\cos\theta\,w
  =\cos\theta\,v_\theta,
\end{align}
  where $v_\theta:=\cos\theta\,u+\sin\theta\,w$.
  Moreover, since $w\in V_{02}$ and $$\rho(a)^2 u = \rho(a^2) u = \rho(c_1+c_2)u = u,
  $$
  we have
  \begin{align}\label{eq2:theta frame}
      \rho(c_1(\theta)) w &=
      \rho(\cos^2\theta\,c_1+\sin^2\theta\,c_2+\sin\theta\cos\theta\,a)w\\
      &= \sin^2\theta w + \sin\theta\cos\theta \rho(a)^2 u\\
      &= \sin^2\theta w + \sin\theta\cos\theta \, u
      =\sin \theta v_\theta.
  \end{align}
Therefore, by \eqref{eq1:theta frame} and \eqref{eq2:theta frame} we obtain
\begin{align*}
    \rho(c_1(\theta))v_\theta =v_\theta
\end{align*}
and this implies that 
$v_\theta$ lies in the space $V_{10}$ of the new frame. 
Applying Lemma~\ref{lem:peirce} for the new frame gives
\begin{equation}\label{eq1:v theta}
    \Theta(v_\theta,v_\theta)=\lambda\,c_1(\theta)
\end{equation} 
for some $\lambda\in\mathbb C$.

On the other hand, Lemma~\ref{lem:peirce} for $c_1,\ldots, c_r$ gives
$$
\Theta(u,u)=q(u)c_1,\quad \Theta(w,w)=q'(w)c_2, \quad
\text{ and } \quad \Theta(u,w)\in V_{12}.
$$
Hence
\begin{equation}\label{eq2:v theta}
    \begin{aligned}
         \Theta(v_\theta,v_\theta)
         &= \cos^2\theta \Theta(u,u) + 2\cos\theta\sin\theta \Theta(u,w) + \sin^2\theta \Theta(w,w)\\
         &=\cos^2\theta\,q(u)\,c_1+\sin^2\theta\,q'(w)\,c_2
  +2\sin\theta\cos\theta\,\Theta(u,w)
    \end{aligned}
\end{equation}
Comparing the components in $V_{11}$, $V_{22}$ and $V_{12}$ for
$\theta\in(0,\frac\pi2)$ in \eqref{eq1:v theta} and \eqref{eq2:v theta} gives $$\lambda=q(u)=q'(w)\quad\text{ and } \quad
\Theta(u,w)=\tfrac12q(u)\,a.
$$
It complete the proof of the lemma.
\end{proof}

\begin{lemma}\label{lem:q0}
For every frame and every $u\in V_{10}$, $q(u)=0$.
\end{lemma}

\begin{proof}
Let $0\neq u\in V_{10}$ and $R_u:=\{\rho(a)u\in V_{20} : a\in A_{12}\}$, a real subspace of
$V_{20}$. For $0\neq a\in A_{12}$, we have
$$
  \rho(a)^2u=\rho(a^2)u=\tfrac12|a|^2\,\rho(c_1+c_2)u=\tfrac12 |a|^2u\neq0,
$$
so $a\mapsto\rho(a)u$ is injective and $\dim_{\mathbb R}R_u=\dim_{\mathbb R} A_{12}$.

We claim $R_u\cap\sqrt{-1}R_u\neq\{0\}$. Since $\dim_{\mathbb R}V_{20}=2\dim_{\mathbb R} A_{20}$,
we have $$
\dim_{\mathbb R}(R_u\cap\sqrt{-1}R_u)\ge 2\dim_{\mathbb R}A_{12} -2\dim_{\mathbb R}A_{20},
$$ which equals $4$ for
$II_{2k+1}$ and $E_{16}$. 
For $I_{r,s}$, realize
$V=M_{r,s}(\mathbb C)$ with $e=(I_r\ 0)$, so that $V_{10}$ consists of the
matrices $(0\ \ e_1x)$ with $x$ a row vector, $A_{12}=\{zE_{12}+\bar zE_{21}:z\in\mathbb C\}$,
and $\rho(a)$ is left multiplication. 
Then since we have
$$
\rho(zE_{12}+\bar zE_{21})(0\ \ e_1x)=(0\ \ \bar z\,e_2x),
$$
 $R_u$ is a
complex line.
Hence, for all cases, there are $a,a'\in A_{12}$ with $\rho(a')u=\sqrt{-1}\,\rho(a)u\neq0$.
In particular, $a\neq0$. Since $\Theta$ is complex bilinear, Lemma~\ref{lem:key}
gives
$$
  \tfrac12q(u)\,a'=\Theta(u,\rho(a')u)=\sqrt{-1}\,\Theta(u,\rho(a)u)
  =\tfrac12\sqrt{-1}\,q(u)\,a ,
$$
that is, \ $q(u)\,(a'-\sqrt{-1}\,a)=0$ in $V_{12}=A_{12}\oplus\sqrt{-1}A_{12}$.
As $a\neq0$, $a'-\sqrt{-1}\,a\neq0$, and therefore $q(u)=0$.
\end{proof}

Let $c$ be a primitive idempotent of $X$ and complete it to a frame with
$c_1=c$. 
By Lemma~\ref{lem:peirce} the $\mathbb Cc$-component of $\Theta(u,u)$ is
$\Theta(\pi_1u,\pi_1u)=q(\pi_1u)\,c$, which vanishes by Lemma~\ref{lem:q0}. 
Thus $\Tr\bigl(c \,\Theta(u,u)\bigr)=0$ for every primitive idempotent
$c$ and every $u\in V_1(e)$. 
Since primitive idempotents span $X$, and the trace
form is nondegenerate on $V_2(e)=X\oplus\sqrt{-1}X$, we obtain $\Theta(u,u)=0$ for all
$u$. By polarization $\Theta=0$, that is, \ $H=C_\xi^{-1}\circ A$.
It completes the proof of Theorem~\ref{main2}~\eqref{higher rank}.
\begin{remark}
    We need the irreducibility of the domain $\Omega$ for $A_{12}\neq \{0\}$
    and to check $R_u\cap\sqrt{-1}R_u\neq 0$.
\end{remark}

\section{Proof of Theorem~\ref{thm:ball}}\label{Ball}
\begin{proof}[Proof of Theorem~\ref{thm:ball}]
    {\bf \eqref{affine homogeneous}: }
    Let $P\colon \mathcal S \to D_\sigma$ be a biholomorphism defined by 
    $$
    P(w,z):=\bigg(w+ {\sqrt{-1}}\sum_{j=1}^{n-1} \sigma_jz_j^2, z \bigg){=\Phi_{\Theta_\sigma}^{-1}(w,z)}.
    $$
    {Indeed, for $\zeta=w+\sqrt{-1}\sum_j\sigma_jz_j^2$ we have $\im\zeta=\im w+\re\sum_j\sigma_jz_j^2$, and hence $P(\mathcal S)=D_\sigma$.}
    For $a\in\mathbb R$, $c\in \mathbb C^{n-1}$, $r>0$ and {a unitary matrix $U\in U(n-1)$}, let $T_a$, $T_c$, $D_r$, $E_U$ be automorphisms of $\mathcal S$ defined by
\begin{equation}\nonumber
    \begin{aligned}
        T_a(w,z) &= (w+a, z),\qquad
        T_c(w,z) = (w+2\sqrt{-1}z\cdot\overline c + \sqrt{-1}|c|^2, z+c),\\
        D_r(w,z) &= (r^2w, rz),\qquad
        E_U(w,z) = (w, U(z)) ,
        \end{aligned}
\end{equation}
respectively, where $z\cdot \overline c = \sum_{j=1}^{n-1} z_j\overline c_j$. 
Define the automorphisms 
$$
\widehat T_a := P\circ T_a\circ P^{-1}, \qquad
\widehat T_c:=P\circ T_c\circ P^{-1},
$$
$$
\widehat D_r:=P\circ D_r\circ P^{-1} \quad\text{ and } \quad
\widehat E_U:=P\circ E_U\circ P^{-1}
$$
of $D_\sigma$ {are given by} 
\begin{equation}\nonumber
\begin{aligned}
        \widehat T_a(\zeta, \eta) &= (\zeta +a, \eta),\qquad  \widehat D_r(\zeta,\eta) = (r^2\zeta, r\eta ), \\
        \widehat T_c(\zeta, \eta) &= \bigg(
        \zeta + 2\sqrt{-1} \eta\cdot \overline c +2{\sqrt{-1}}\sum_{j=1}^{n-1} \sigma_jc_j\eta_j + \sqrt{-1}|c|^2 + {\sqrt{-1}}\sum_{j=1}^{n-1}\sigma_j c_j^2  , \,\eta +c\bigg){,}\\
        \widehat E_U(\zeta, \eta) &= \bigg(\zeta -{\sqrt{-1}}\sum_{j=1}^{n-1}\sigma_j\eta_j^2 + {\sqrt{-1}}\sum_{j=1}^{n-1}\sigma_j {(U\eta)}_j^2, \,U(\eta) \bigg).
        \end{aligned}
\end{equation}
Note that $\widehat T_a$, $\widehat T_c$, $\widehat D_r$ are affine, whereas $\widehat E_U$ is not affine unless {$U^t\operatorname{diag}(\sigma)U=\operatorname{diag}(\sigma)$}. 
Since $T_a$, $T_c$, {$D_r$} generate a group acting transitively on $\mathcal S$, the affine automorphisms $\widehat T_a$, $\widehat T_c$, {$\widehat D_r$} generate a group acting transitively on {$D_\sigma$. Hence $D_\sigma$} is affine homogeneous{, and it is biholomorphic to $\mathcal S$ and hence to $\mathbb B^n$}.

{\bf \eqref{biholo to Bn}:} By Theorem~\ref{main2}, any affine homogeneous domain $D$ biholomorphic to $\mathbb B^n$ is {affinely} equivalent to {$\Phi_\Theta^{-1}(\mathcal S)$ for a complex symmetric bilinear map $\Theta\colon\mathbb C^{n-1}\times\mathbb C^{n-1}\to\mathbb C$, that is, to} the domain
$$
\{(w,z)\in\mathbb C\times\mathbb C^{n-1} : \im w > |z|^2+{\re(z^tMz)} \},
$$
where $M$ is a {complex} symmetric matrix {with $z^tMz=\frac{\sqrt{-1}}2\Theta(z,z)$}. 
Since $M=U^t\operatorname{diag}(\sigma)U$ for a unitary matrix $U$ with $\sigma_1\ge\cdots\ge\sigma_{n-1}\ge0$, and the linear change of coordinates $(w,z)\mapsto(w,Uz)$ preserves $|z|^2$,  $D$ is affinely equivalent to $D_\sigma${.}

{\bf \eqref{convex}:} For $\zeta:= x +\sqrt{-1}y$ and $\eta_j := x_j +\sqrt{-1} y_j$, the defining function 
$$
\rho(\zeta, \eta):= -y + \sum_{j=1}^{n-1} \bigl({(1+\sigma_j)x_j^2 + (1-\sigma_j)y_j^2}\bigr)
$$
of $D_\sigma${, where we used $|\eta_j|^2+\re(\sigma_j\eta_j^2)=(1+\sigma_j)x_j^2+(1-\sigma_j)y_j^2$,} has {real} Hessian 
$$
D^2\rho \;=\; 2
\begin{pmatrix}
0 & 0& 0 & \cdots & 0\\
0& {M_1} & 0 & \cdots & 0\\
0 & 0& {M_2} & \cdots & 0\\
\vdots & \vdots & \vdots & \ddots & \vdots\\
0 & 0& 0 & \cdots & {M_{n-1}}
\end{pmatrix},
\quad \text{where }
{M_j}=\begin{pmatrix}
{1+\sigma_j}&{0}\\ {0}&{1-\sigma_j}
\end{pmatrix},
$$
and {the first diagonal block is the} $2 \times 2$ zero matrix. 
{Since $D_\sigma=\{y>q\}$ with the quadratic form $q=\rho+y$ in the remaining variables, $D_\sigma$ is convex if and only if $q$ is convex, that is, if and only if $D^2\rho$ is positive semidefinite. This holds if and only if $\sigma_j\le1$ for all $j$, that is, $\sigma_1\le1$.}

{\bf \eqref{affinely equivalent}:} 
Let $A\colon D_\sigma\to D_\mu$ {be} an affine biholomorphism and denote by $\rho_\sigma$, $\rho_\mu$ their defining functions {as in \eqref{convex}}.
{The affine automorphisms $\widehat T_a$ and $\widehat T_c$ of $D_\mu$ act transitively on $\partial D_\mu$, since $T_a$ and $T_c$ act transitively on $\partial\mathcal S$. Hence} we may assume that $A(0)=0${, and $A$ is linear}.
{Write} 
$$
A(\zeta, \eta) = (a_{11}\zeta +a_{12}\eta, a_{21}\zeta +a_{22}\eta ).
$$
{Since $A(\partial D_\sigma)=\partial D_\mu$, the quadratic polynomial $\rho_\mu\circ A$ vanishes on the real hypersurface $\{\rho_\sigma=0\}$. The polynomial $\rho_\sigma$ is irreducible and its zero set is a smooth hypersurface, and hence $\rho_\mu\circ A=\ell\rho_\sigma$ for a real polynomial $\ell$ of degree at most one. Comparing the terms of degree three shows that $\ell$ is constant, and $\ell=\lambda>0$ since $A(D_\sigma)=D_\mu$.}
By composing {$A$ with the dilation $\widehat D_r$ of $D_\mu$, which satisfies $\rho_\mu\circ\widehat D_r=r^2\rho_\mu$}, we may assume that $\lambda=1$.
This implies that 
\begin{equation}\label{boundary equation}
\begin{aligned}
&-\im (a_{11}\zeta +a_{12}\eta)  +|a_{21}\zeta +a_{22}\eta|^2 
+ \sum \mu_j{\re} (a_{21}\zeta +a_{22}\eta)_j^2\\
&=-\im \zeta +|\eta|^2 +\sum{\re \,} \sigma_j \eta_j^2.
\end{aligned}
\end{equation}
{Comparing the linear terms in} $\eta$ {gives} $a_{12}=0$, {and comparing the linear terms in} $\zeta$ gives $a_{11}=1$.
Considering the second order terms in $\zeta$, we obtain 
$$
|a_{21}\zeta|^2 + \sum \mu_j{\re} (a_{21}\zeta)_j^2=0.
$$
{Putting $\zeta = e^{\sqrt{-1}\theta}$ in this equation and integrating} over $\theta\in [0,2\pi]$, we obtain $|a_{21}|^2 =0$, which implies that $a_{21}=0$.
Now \eqref{boundary equation} is 
\begin{equation}\label{boundary equation2}
\begin{aligned}
|a_{22}\eta|^2 
+ \sum \mu_j{\re} (a_{22}\eta)_j^2
= |\eta|^2 +\sum\sigma_j {\re}\, \eta_j^2.
\end{aligned}
\end{equation}
{In a similar way, replacing} $\eta$ by $\eta e^{\sqrt{-1}\theta}$ {and integrating}, we obtain $|a_{22}\eta|^2 = |\eta|^2${,} which implies that $a_{22}$ is unitary.
By \eqref{boundary equation2}{, we have $\re\sum\mu_j(a_{22}\eta)_j^2=\re\sum\sigma_j\eta_j^2$ for all $\eta$. Replacing $\eta$ by $\eta e^{\sqrt{-1}\theta}$ again, we obtain} 
$$
 \sum \mu_j(a_{22}\eta)_j^2
= \sum\sigma_j \eta_j^2,
$$
which implies 
$$
\eta^{{t}}(a_{22}^t\text{diag}(\mu)a_{22})\eta=\eta^t\text{diag}(\sigma)\eta,
$$
for all $\eta\in\mathbb C^{n-1}$.
In particular, 
$$
a_{22}^t\text{diag}(\mu)a_{22}=\text{diag}(\sigma).
$$
{Since $a_{22}$ and $a_{22}^t$ are unitary, the singular values of $\operatorname{diag}(\sigma)$ and $\operatorname{diag}(\mu)$ coincide. Since $\sigma$ and $\mu$ are both nonnegative and in decreasing order, we have $\sigma=\mu$. Finally, the Siegel domains of the second kind biholomorphic to $\mathbb B^n$ are affinely equivalent to $\mathcal S=D_0$~\cite{KMO70}, and hence $D_\sigma$ is affinely equivalent to a Siegel domain if and only if $\sigma=0$.}
\end{proof}

\section*{Declaration of generative AI and AI-assisted technologies in the manuscript preparation process}
During the preparation of this work the authors used Claude Claude (Anthropic, Claude Opus 5.5) to improve the language and presentation of the manuscript, to suggest additional details in the proofs of Lemma~\ref{lem:key}, Lemma~\ref{lem:peirce} and Lemma~\ref{g-}. After using this tool, the authors reviewed and edited the content as needed and take full responsibility for the content of the published article.

\end{document}